\documentclass[reqno,12pt,a4paper]{amsart}

\usepackage{mathrsfs}
\usepackage{amssymb}
\usepackage{amsfonts}
\usepackage{latexsym}
\usepackage{amsthm}

\usepackage{pictex}
\usepackage{graphicx}
\def\lb{\label}

\newcommand{\er}[1]{\textrm{(\ref{#1})}}

\begin{document}


\renewcommand{\theequation}{\arabic{section}.\arabic{equation}}
\theoremstyle{plain}
\newtheorem{theorem}{\bf Theorem}[section]
\newtheorem{lemma}[theorem]{\bf Lemma}
\newtheorem{corollary}[theorem]{\bf Corollary}
\newtheorem{proposition}[theorem]{\bf Proposition}
\newtheorem{definition}[theorem]{\bf Definition}
\newtheorem{remark}[theorem]{\it Remark}

\def\a{\alpha}  \def\cA{{\mathcal A}}     \def\bA{{\bf A}}  \def\mA{{\mathscr A}}
\def\b{\beta}   \def\cB{{\mathcal B}}     \def\bB{{\bf B}}  \def\mB{{\mathscr B}}
\def\g{\gamma}  \def\cC{{\mathcal C}}     \def\bC{{\bf C}}  \def\mC{{\mathscr C}}
\def\G{\Gamma}  \def\cD{{\mathcal D}}     \def\bD{{\bf D}}  \def\mD{{\mathscr D}}
\def\d{\delta}  \def\cE{{\mathcal E}}     \def\bE{{\bf E}}  \def\mE{{\mathscr E}}
\def\D{\Delta}  \def\cF{{\mathcal F}}     \def\bF{{\bf F}}  \def\mF{{\mathscr F}}
\def\c{\chi}    \def\cG{{\mathcal G}}     \def\bG{{\bf G}}  \def\mG{{\mathscr G}}
\def\z{\zeta}   \def\cH{{\mathcal H}}     \def\bH{{\bf H}}  \def\mH{{\mathscr H}}
\def\e{\eta}    \def\cI{{\mathcal I}}     \def\bI{{\bf I}}  \def\mI{{\mathscr I}}
\def\p{\psi}    \def\cJ{{\mathcal J}}     \def\bJ{{\bf J}}  \def\mJ{{\mathscr J}}
\def\vT{\Theta} \def\cK{{\mathcal K}}     \def\bK{{\bf K}}  \def\mK{{\mathscr K}}
\def\k{\kappa}  \def\cL{{\mathcal L}}     \def\bL{{\bf L}}  \def\mL{{\mathscr L}}
\def\l{\lambda} \def\cM{{\mathcal M}}     \def\bM{{\bf M}}  \def\mM{{\mathscr M}}
\def\L{\Lambda} \def\cN{{\mathcal N}}     \def\bN{{\bf N}}  \def\mN{{\mathscr N}}
\def\m{\mu}     \def\cO{{\mathcal O}}     \def\bO{{\bf O}}  \def\mO{{\mathscr O}}
\def\n{\nu}     \def\cP{{\mathcal P}}     \def\bP{{\bf P}}  \def\mP{{\mathscr P}}
\def\r{\rho}    \def\cQ{{\mathcal Q}}     \def\bQ{{\bf Q}}  \def\mQ{{\mathscr Q}}
\def\s{\sigma}  \def\cR{{\mathcal R}}     \def\bR{{\bf R}}  \def\mR{{\mathscr R}}
\def\S{\Sigma}  \def\cS{{\mathcal S}}     \def\bS{{\bf S}}  \def\mS{{\mathscr S}}
\def\t{\tau}    \def\cT{{\mathcal T}}     \def\bT{{\bf T}}  \def\mT{{\mathscr T}}
\def\f{\phi}    \def\cU{{\mathcal U}}     \def\bU{{\bf U}}  \def\mU{{\mathscr U}}
\def\F{\Phi}    \def\cV{{\mathcal V}}     \def\bV{{\bf V}}  \def\mV{{\mathscr V}}
\def\P{\Psi}    \def\cW{{\mathcal W}}     \def\bW{{\bf W}}  \def\mW{{\mathscr W}}
\def\o{\omega}  \def\cX{{\mathcal X}}     \def\bX{{\bf X}}  \def\mX{{\mathscr X}}
\def\x{\xi}     \def\cY{{\mathcal Y}}     \def\bY{{\bf Y}}  \def\mY{{\mathscr Y}}
\def\X{\Xi}     \def\cZ{{\mathcal Z}}     \def\bZ{{\bf Z}}  \def\mZ{{\mathscr Z}}
\def\O{\Omega}

\def\bc{{\bf c}}
\def\be{{\bf e}}  \def\bp{{\bf p}} \def\bq{{\bf q}}  \def\br{{\bf r}}
\def\bv{{\bf v}} \def\bu{{\bf u}}
\def\Om{\Omega}
\def\bbD{\pmb \Delta}
\def\mm{\mathrm m}
\def\mn{\mathrm n}

\newcommand{\mc}{\mathscr {c}}

\newcommand{\gA}{\mathfrak{A}}          \newcommand{\ga}{\mathfrak{a}}
\newcommand{\gB}{\mathfrak{B}}          \newcommand{\gb}{\mathfrak{b}}
\newcommand{\gC}{\mathfrak{C}}          \newcommand{\gc}{\mathfrak{c}}
\newcommand{\gD}{\mathfrak{D}}          \newcommand{\gd}{\mathfrak{d}}
\newcommand{\gE}{\mathfrak{E}}
\newcommand{\gF}{\mathfrak{F}}           \newcommand{\gf}{\mathfrak{f}}
\newcommand{\gG}{\mathfrak{G}}           \newcommand{\gog}{\mathfrak{g}}
\newcommand{\gH}{\mathfrak{H}}           \newcommand{\gh}{\mathfrak{h}}
\newcommand{\gI}{\mathfrak{I}}           \newcommand{\gi}{\mathfrak{i}}
\newcommand{\gJ}{\mathfrak{J}}           \newcommand{\gj}{\mathfrak{j}}
\newcommand{\gK}{\mathfrak{K}}            \newcommand{\gk}{\mathfrak{k}}
\newcommand{\gL}{\mathfrak{L}}            \newcommand{\gl}{\mathfrak{l}}
\newcommand{\gM}{\mathfrak{M}}            \newcommand{\gm}{\mathfrak{m}}
\newcommand{\gN}{\mathfrak{N}}            \newcommand{\gn}{\mathfrak{n}}
\newcommand{\gO}{\mathfrak{O}}
\newcommand{\gP}{\mathfrak{P}}             \newcommand{\gp}{\mathfrak{p}}
\newcommand{\gQ}{\mathfrak{Q}}             \newcommand{\gq}{\mathfrak{q}}
\newcommand{\gR}{\mathfrak{R}}             \newcommand{\gr}{\mathfrak{r}}
\newcommand{\gS}{\mathfrak{S}}              \newcommand{\gs}{\mathfrak{s}}
\newcommand{\gT}{\mathfrak{T}}             \newcommand{\gt}{\mathfrak{t}}
\newcommand{\gU}{\mathfrak{U}}             \newcommand{\gu}{\mathfrak{u}}
\newcommand{\gV}{\mathfrak{V}}             \newcommand{\gv}{\mathfrak{v}}
\newcommand{\gW}{\mathfrak{W}}             \newcommand{\gw}{\mathfrak{w}}
\newcommand{\gX}{\mathfrak{X}}               \newcommand{\gx}{\mathfrak{x}}
\newcommand{\gY}{\mathfrak{Y}}              \newcommand{\gy}{\mathfrak{y}}
\newcommand{\gZ}{\mathfrak{Z}}           \newcommand{\gz}{\mathfrak{z}}

\newcommand{\tA}{\texttt{A}}            \newcommand{\ta}{\texttt{a}}
\newcommand{\tB}{\texttt{B}}          \newcommand{\tb}{\texttt{b}}
\newcommand{\tC}{\texttt{C}}          \newcommand{\tc}{\texttt{c}}
\newcommand{\tD}{\texttt{D}}          \newcommand{\td}{\texttt{d}}
\newcommand{\tE}{\texttt{E}}
\newcommand{\tF}{\texttt{F}}           \newcommand{\tf}{\texttt{f}}
\newcommand{\tG}{\texttt{G}}           \newcommand{\tg}{\texttt{g}}
\newcommand{\tH}{\texttt{H}}           
\newcommand{\tI}{\texttt{I}}           \newcommand{\ti}{\texttt{i}}
\newcommand{\tJ}{\texttt{J}}           \newcommand{\tj}{\texttt{j}}
\newcommand{\tK}{\texttt{K}}            \newcommand{\tk}{\texttt{k}}
\newcommand{\tL}{\texttt{L}}            \newcommand{\tl}{\texttt{l}}
\newcommand{\tM}{\texttt{M}}            \newcommand{\tm}{\texttt{m}}
\newcommand{\tN}{\texttt{N}}            \newcommand{\tn}{\texttt{n}}
\newcommand{\tO}{\texttt{O}}
\newcommand{\tP}{\texttt{P}}             \newcommand{\tp}{\texttt{p}}
\newcommand{\tQ}{\texttt{Q}}             \newcommand{\tq}{\texttt{q}}
\newcommand{\tR}{\texttt{R}}             \newcommand{\tr}{\texttt{r}}
\newcommand{\tS}{\texttt{S}}              \newcommand{\ts}{\texttt{s}}
\newcommand{\tT}{\texttt{T}}             
\newcommand{\tU}{\texttt{U}}             \newcommand{\tu}{\texttt{u}}
\newcommand{\tV}{\texttt{V}}             \newcommand{\tv}{\texttt{v}}
\newcommand{\tW}{\texttt{W}}             \newcommand{\tw}{\texttt{w}}
\newcommand{\tX}{\texttt{X}}               \newcommand{\tx}{\texttt{x}}
\newcommand{\tY}{\texttt{Y}}              \newcommand{\ty}{\texttt{y}}
\newcommand{\tZ}{\texttt{Z}}           \newcommand{\tz}{\texttt{z}}

\def\ve{\varepsilon} \def\vt{\vartheta} \def\vp{\varphi}  \def\vk{\varkappa}
\def\vr{\varrho} \def\vs{\varsigma}

\def\A{{\mathbb A}} \def\B{{\mathbb B}} \def\C{{\mathbb C}}
\def\dD{{\mathbb D}} \def\E{{\mathbb E}} \def\dF{{\mathbb F}} \def\dG{{\mathbb G}}
\def\H{{\mathbb H}}\def\I{{\mathbb I}} \def\J{{\mathbb J}} \def\K{{\mathbb K}}
\def\dL{{\mathbb L}}\def\M{{\mathbb M}} \def\N{{\mathbb N}} \def\dO{{\mathbb O}}
\def\dP{{\mathbb P}} \def\dQ{{\mathbb Q}} \def\R{{\mathbb R}}\def\dS{{\mathbb S}} \def\T{{\mathbb T}}
\def\U{{\mathbb U}} \def\V{{\mathbb V}}\def\W{{\mathbb W}} \def\X{{\mathbb X}}
\def\Y{{\mathbb Y}} \def\Z{{\mathbb Z}}

\def\dk{{\Bbbk}}


\def\la{\leftarrow}              \def\ra{\rightarrow}     \def\Ra{\Rightarrow}
\def\ua{\uparrow}                \def\da{\downarrow}
\def\lra{\leftrightarrow}        \def\Lra{\Leftrightarrow}

\def\lan{\langle} \def\ran{\rangle}


\def\lt{\biggl}                  \def\rt{\biggr}
\def\ol{\overline}               \def\wt{\widetilde}
\def\no{\noindent}


\let\ge\geqslant                 \let\le\leqslant
\def\lan{\langle}                \def\ran{\rangle}
\def\/{\over}                    \def\iy{\infty}
\def\sm{\setminus}               \def\es{\emptyset}
\def\ss{\subset}                 \def\ts{\times}
\def\pa{\partial}                \def\os{\oplus}
\def\om{\ominus}                 \def\ev{\equiv}
\def\iint{\int\!\!\!\int}        \def\iintt{\mathop{\int\!\!\int\!\!\dots\!\!\int}\limits}
\def\wh{\widehat}
\def\bs{\backslash}
\def\na{\nabla}
\def\ti{\tilde}
\def\hb{\hbar}
\def\cd{\centerdot}
\def\we{\wedge}

\def\sh{\mathop{\mathrm{sh}}\nolimits} \def\ch{\mathop{\mathrm{ch}}\nolimits}
\def\all{\mathop{\mathrm{all}}\nolimits}
\def\Area{\mathop{\mathrm{Area}}\nolimits}
\def\arg{\mathop{\mathrm{arg}}\nolimits}
\def\const{\mathop{\mathrm{const}}\nolimits}
\def\det{\mathop{\mathrm{det}}\nolimits}
\def\diag{\mathop{\mathrm{diag}}\nolimits}
\def\diam{\mathop{\mathrm{diam}}\nolimits}
\def\dim{\mathop{\mathrm{dim}}\nolimits}
\def\dist{\mathop{\mathrm{dist}}\nolimits}
\def\Im{\mathop{\mathrm{Im}}\nolimits}
\def\Iso{\mathop{\mathrm{Iso}}\nolimits}
\def\Ker{\mathop{\mathrm{Ker}}\nolimits}
\def\Lip{\mathop{\mathrm{Lip}}\nolimits}
\def\rank{\mathop{\mathrm{rank}}\limits}
\def\Ran{\mathop{\mathrm{Ran}}\nolimits}
\def\Re{\mathop{\mathrm{Re}}\nolimits}
\def\Res{\mathop{\mathrm{Res}}\nolimits}
\def\res{\mathop{\mathrm{res}}\limits}
\def\sign{\mathop{\mathrm{sign}}\nolimits}
\def\span{\mathop{\mathrm{span}}\nolimits}
\def\supp{\mathop{\mathrm{supp}}\nolimits}
\def\Tr{\mathop{\mathrm{Tr}}\nolimits}
\def\BBox{\hspace{1mm}\vrule height6pt width5.5pt depth0pt \hspace{6pt}}
\def\where{\mathop{\mathrm{where}}\nolimits}
\def\as{\mathop{\mathrm{as}}\nolimits}
\def\1{1\!\!1}
\def\sp{\mathop{\mathrm{sp}}\nolimits}



\def\di{\diamond}

\def\Oplus{\bigoplus\nolimits}



\def\qqq{\qquad}
\def\qq{\quad}
\let\ge\geqslant
\let\le\leqslant
\let\geq\geqslant
\let\leq\leqslant
\newcommand{\ca}{\begin{cases}}
\newcommand{\ac}{\end{cases}}
\newcommand{\ma}{\begin{pmatrix}}
\newcommand{\am}{\end{pmatrix}}
\renewcommand{\[}{\begin{equation}}
\renewcommand{\]}{\end{equation}}
\def\eq{\begin{equation}}
\def\qe{\end{equation}}
\def\[{\begin{equation}}
\def\bu{\bullet}
\def\ced{\centerdot}
\def\tes{\textstyle}
\def\ci{\circ}
\def\fl{\flat}



\title[Isomorphic inverse impedance problems]{Isomorphic inverse impedance problems}

\date{\today}

\author[Evgeny Korotyaev]{Evgeny Korotyaev}

\address{Department of Analysis,
Saint-Petersburg State University,   Universitetskaya nab. 7/9, St.
Petersburg, 199034, Russia, \ korotyaev@gmail.com}



\begin{abstract}
We study isomorphic inverse spectral problems for Sturm--Liouville
operators in impedance (weighted) form on the unit interval under
Dirichlet, Neumann, and two types of mixed boundary conditions. Each
inverse problem is represented by a spectral mapping from the space
of logarithmic derivatives of the weight to the corresponding space
of spectral data. We construct a four-spectra mapping and
lamplighter mappings and describe their properties, including
 bijection. Using these mappings, we show that all two-spectrum mappings, as
well as mappings combining one spectrum with norming constants, are
real analytic bijections and pairwise isomorphic via explicit
automorphisms. Finally, we consider replacing mappings, establish
trace formulas, canonical symplectic relations, and a complete
equivalence with symmetric Zakharov-Shabat operators.
\end{abstract}

\maketitle

\begin{quotation}
\begin{center}
{\bf Table of Contents}
\end{center}

\vskip 6pt

{\footnotesize

1. Introduction and main results \hfill \pageref{Sec1}\ \ \ \ \

2. Impedance problems on the unit interval  \hfill \pageref{Sec2}\ \
\ \ \

3. Generic Zakharov--Shabat operators \hfill \pageref{Sec3}\ \ \ \ \

4. Symmetric Zakharov--Shabat operators and weighted operators
\hfill \pageref{Sec4}\ \ \ \ \

5. Isomorphic inverse problems \hfill \pageref{Sec5}\ \ \ \ \

 }
\end{quotation}


\section {Introduction and main results \lb{Sec1}}
\setcounter{equation}{0}

\subsection{Introduction}

We study isomorphic inverse problems for a Sturm--Liouville equation
on the unit interval $[0,1]$, written in impedance form (also called
the weighted form):
\[
\lb{e1}
 -w ^{-2}(w
^2f')'=-f''-2uf'=\l^2 f,
\]
under the basic boundary conditions. Here and below, $f'$ denotes
differentiation with respect to the first variable. The weight $w$
is positive and is defined by
 $$
 w(x)=e^{ \int_0^xu(t)dt},\qqq u={w'\/w}\in \cL:=L^2([0,1],\R),
 $$
where the real Hilbert space $\cL$ is equipped with the norm
$\|u\|^2= \int_0^1u^2(x)dx$, and in general, $w(0)\ne w(1)$. This
problem is motivated by inverse problems arising from the
propagation of  one-dimensional waves in an inhomogeneous elastic
medium. The corresponding mathematical model is $(\b u_y)_y=\a
u_{tt}$, where $u$ denotes the shear displacement, $\a$ the density,
and $\b$ the shear modulus. Even when the coefficients are
nonsmooth,  we can perform the change of variables
$$
x(y)=\int_0^y (\a(s)/\b(s))^{1\/2}ds, \qqq w(x)=[\a(y(x))
\b(y(x))]^{1\/4}.
$$
In the new variable, the equation becomes $-(w^2u_x)'=w^2u_{tt}$.
Separation of  variables, or equivalently passage from the time
domain to the frequency domain, then yields equation \er{e1}. This
model arises in several applications, including free longitudinal
vibrations of a thin, straight rod (see \cite{G86}), speech
production in the vocal tract (see \cite{So84}), wave propagation in
a duct (see \cite{WF90}), and transmission-line synthesis (see
\cite{GD88}). Another related application is the study of torsional
vibrations of the Earth; see \cite{Be81} for further geophysical
models.  We also note that  the equation $-f_{tt}=z^2\a^2(t)f$
arises in the scattering of a few particles in an external,
homogeneous, time-periodic magnetic field
$B(t)=z\a(t)(0,0,1)\in\R^3$, where $z$ is the field amplitude and
$\a(t)$ is a $1$-periodic function; see \cite{K89}. For background
on weighted operators on a finite interval, see
\cite{An88,CM93,CM93x}; for the periodic case, see \cite{K00,KK00}.

Inverse spectral problems are commonly studied from four complementary perspectives:

\noindent (i) Uniqueness: proving that the spectral data
(eigenvalues together with some additional parameters) determine the potential uniquely;\\
(ii) Reconstruction: recovering the potential from the spectral data;\\
(iii) Characterization: describing all spectral data corresponding to
a fixed class of potentials; \\
(iv) Stability: obtaining  two-sided estimates relating the
potential and the spectral data.


Here we focus on an additional property: the isomorphism of inverse problems.

\no {\bf Definition.} {\it Let $f$ and $f_o$ be mappings from a
Hilbert space ${\mathcal K}$ to a set $X$. They are called isomorphic if
$f_o=f\circ U$ for some possibly nonlinear isomorphism $U$ of
$\mathcal K$ onto itself.}

If either inverse problem is bijective, then $U$ is uniquely
determined  and is a canonical automorphism of $\mathcal K$. We
record several consequences of this notion. Suppose that two inverse
problems are isomorphic. Then the following properties are
equivalent for the two problems.

\no 1) The first problem has any one of properties (i)--(iv) if and
only  if the second problem has that property. For example,
uniqueness holds for the first problem if and only if it holds for
the second.

\no 2) The eigenvalues of the first problem have a given asymptotic
behavior for each potential if and only if the eigenvalues of the
second problem have the corresponding behavior.

\no 3) The first problem admits a trace formula if and only if  the
second problem admits the corresponding formula.

In order to present the main results we define the weighted
(impedance) operators $\I_{11}$ and $\I_{22}$  on $[0,1]$ with
Dirichlet and Neumann boundary conditions, respectively:
\[
\lb{DN}
\begin{aligned}
&    \I_{11}y=-w^{-2}(w^2y')', \qqq y(0)=y(1)=0, \qq {\rm
eigenvalues} \ \hat\m_n^2,\  n\in \N,
\\
&   \I_{22}y=-w^{-2}(w^2y')', \qqq  y'(0)=y'(1)=0,\qq {\rm
eigenvalues} \ \hat\n_n^2, \ n\ge 0,
\end{aligned}
\]
and denote their eigenvalues by $\hat\mu_n^2$ and $\hat\nu_n^2$. We
also consider the operators $\I_{12}$  and $\I_{21}$ with mixed
boundary conditions. Their eigenvalues are denoted by $\hat\t_n^2$
and $\hat\vr_n^2$, respectively; we refer to $\hat\t_n$ and
$\hat\vr_n$ as the mixed eigenfrequencies:
\[
\lb{mbc}
\begin{aligned}
& \I_{12}y=-w^{-2}(w^2y')',\qqq\qqq y(0)=y'(1)=0, \qq{\rm
eigenvalues} \ \hat\t_n^2,\ n\in \N,
\\
& \I_{21}y=-w^{-2}(w^2y')',\qqq \qqq y'(0)=y(1)=0, \qq{\rm
eigenvalues} \ \hat\vr_n^2, \ n\in \N.
\end{aligned}
\]
{\bf Remark.} If $w''/w\in\cL$, then the substitution
$Y(x)=w(x)y(x)$ transforms the problems \er{DN} into the
Schr\"odinger equation $
 -Y''+qY=\l^2 Y$ with $q=u'+u^2={w''\/w}$
where the boundary conditions $y(0)=y(1)=0$ and $y'(0)=y'(1)=0$
become $Y(0)=Y(1)=0$ and $Y'(0)-u(0)Y(0)=Y'(1)-u(1) Y(1)=0$
respectively.

The quantities $\hat\mu_n,\ldots$ are often referred to as
eigenfrequencies;  see, for example, \cite{An88}. The operators
$\I_{ij}$, $i,j=1,2$, act in the Hilbert space $L^2([0,1],w^2(x)dx)$
equipped with the norm $\|y\|_w^2=\int_0^1|y|^2w^2dx$. Various
approaches to inverse spectral theory are presented in the
monographs \cite{L87}, \cite{LS91}, \cite{M86}, \cite{PT87},  and
the references cited therein. Results on the spectral problems
\er{DN}--\er{mbc}  can be found in the books \cite{L87}, \cite{M86},
\cite{PT87}. These eigenvalues are simple and satisfy the following
interlacing relations and asymptotic formulas:
\[
\lb{bx}
\begin{aligned}
& 0=\hat\n_0<\ol {\hat\t_1, \hat\vr_1}<\ol {\hat\m_1,\hat\n_1}<\ol
{\hat\t_2, \vr_2}< \ol {\m_2,\n_2}<...,
\\
& \hat\n_n,\hat\m_n=\m_n^o+o(1),\qq \t_n, \vr_n=\t_n^o+o(1)\qq \as \
n\to \iy,
\end{aligned}
\]
where $\ol {u,v}$ denotes $\min \{u,v\}\le \max \{u,v\}$ for
shortness. The unperturbed eigenfrequencies are $\n_0^o=0$,
$\n_n^o=\m_n^o=\pi n$, and $\t_n^o=\vr_n^o=\pi(n-\tfrac12)$ for
$n\ge1$.

We denote by $\F(x,\lambda)$ and $\vT(x,\lambda)$ the fundamental
solutions  of equation \er{e1}, normalized by
$\F(0,\l)=\vT'(0,\l)=0$ and $\F'(0,\l)=\vT (0,\l)=1$. For the
unperturbed case $u=0$,  $\F_0(x,\l)={\sin \l x\/\l}$ and
$\vT_0(x,\l)=\cos\l x$. The eigenfrequencies $\hat\m_n, \hat\t_n$
and $\hat\n_0, \hat\n_n, \hat\vr_n, n\in \N$ are zeros of the
functions $\F(1,\l), \F'(1,\l)$ and $\vT'(1,\l)$, $\vT(1,\l)$
respectively.

\setlength{\unitlength}{1.0mm}
\begin{figure}[h]
\centering
\unitlength 1.0mm 
\begin{picture}(135,25)
\put(5,10){\line(1,0){120.00}}


\put(28,6){$\l_0^+$} \put(30,10){\line(0,1){1.6}}
\put(30,11.6){\line(1,0){20.00}} \put(50,10){\line(0,1){1.6}}
\put(48,6){$\l_1^-$}

\put(35,9){$\ts$} \put(42,9){$\ts$} \put(35,13){$\tau_1$}
\put(42,13){$\varrho_1$}

\put(55,9){$\ts$} \put(61,9){$\ts$} \put(55,12.5){$\mu_1$}
\put(61,12.5){$\nu_1$}

\put(66,6){$\l_1^+$} \put(68,10){\line(0,1){1.6}}
\put(68,11.6){\line(1,0){22.00}} \put(90,10){\line(0,1){1.6}}
\put(88,6){$\l_2^-$} \put(74,9){$\ts$} \put(81,9){$\ts$}
\put(74,13){$\varrho_2$} \put(81,13){$\tau_2$}

\put(95,9){$\ts$} \put(102,9){$\ts$} \put(95,12.5){$\nu_2$}
\put(102,12.5){$\mu_2$}

\put(108,6){$\l_2^+$} \put(110,10){\line(0,1){1.6}}
\put(110,11.6){\line(1,0){15.00}}

\end{picture}

\caption{\footnotesize \!\!\! Periodic $\l_n^\pm$, Dirichlet
$\mu_n$, Neumann $\nu_n$ and mixed $\tau_n$, $\varrho_n$
eigenvalues.} \label{fig1}
\end{figure}
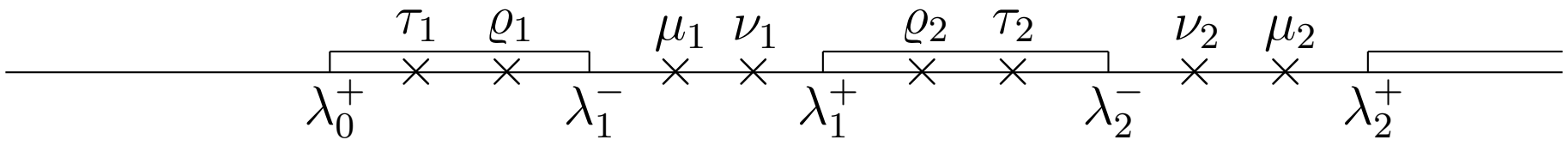

The main goal of this paper is to identify isomorphic inverse
problems  for weighted operators. The first results in this
direction were obtained in \cite{K25}, which treats Sturm--Liouville
operators on the unit interval and on the circle. Subsequent
developments include the study of Jacobi operators by Korotyaev and
Leonova \cite{KL27} and of Zakharov--Shabat operators by Korotyaev
and Zhang \cite{KZ26}. We describe the main  results of the present
article:

\no $\bu$ Generalized mapping of four spectra and the properties of
lamplighter mappings.

\no $\bu$  Isomorphism of classical inverse problems.

\no $\bu$  Isomorphism of replacing inverse problems.

\no $\bu$  Canonical symplectic relations for eigenvalues and
norming constants.

\no $\bu$ Trace formulas.

\subsection{Main results}
When several potentials are under consideration, we write
$\hat\mu_n(u)$,  $\hat\nu_n(u)$, and so on, to make the dependence
on $u$ explicit. We begin with some definitions. Let $\mathcal K$
and $\mathcal S$ be real separable Hilbert spaces, and let $\mathcal
K_\C$ and $\mathcal S_\C$ denote their complexifications. A map
$f:\mathcal K\to\mathcal S$ is called a local real-analytic
isomorphism if, for every $y\in\mathcal K$, it admits an analytic
continuation $\widetilde f$ to a complex neighborhood $\mathcal
V\subset\mathcal K_\C$ of $y$ such that $\widetilde f$ is a
bijection from $\mathcal V$ onto an open subset $\widetilde
f(\mathcal V)\subset\mathcal S_\C$, and both $\widetilde f$ and its
inverse are analytic. We call $f$ a real-analytic bijection (RAB)
from $\mathcal K$ onto $\mathcal S$ if it is bijective and is a
local real-analytic isomorphism. For $p\geq1$, let
$\ell^p=\ell^p(\N)$ denote the real Banach space of sequences
$f=(f_n)_{n\in\N}$ with norm $\|f\|_{(p)}^p=\sum_{n\ge 1} |f_n|^p$,
and let $\|\cdot\|=\|\cdot\|_{(2)}$.

To state our main results, we first introduce a new basic inverse
problem.  Following \cite{K19,K25}, we define the four-spectra map
$\gf: \cL\to \ell^2(\N)$ by
\begin{equation}
\label{dgf} \tes u\to \hat\gf(u)=(\hat\gf_n(u))_{n\in \N},\qq
\hat\gf_{2n-1}={1\/2}(\hat\varrho_n -\hat\tau_n),\qqq
\hat\gf_{2n}={1\/2}(\hat\nu_n -\hat\mu_n), \ \ \ \ \ n\in \N.
\end{equation}

\begin{theorem}
\label{T1} The four-spectra map $\hat\gf: \cL\to \ell^2(\N)$,
defined by \er{dgf},  is a real-analytic bijection between $\cL$ and
$\ell^2(\N)$ and satisfies
\begin{equation}
\label{egf}
\begin{aligned}
 \tes
 {1\/ \sqrt 2}\|\hat\gf(u)\|\leq \|u\|\leq 2\|\hat\gf(u)\|\big(1+\|\hat\gf(u)\|\big)\qqq
 \forall \ u\in\cL.
\end{aligned}
\end{equation}

\end{theorem}

\no {\bf Remark.} Define $\mD$ as the set of all $u\in\cL$ for which
the sequence $(\hat\gf_n(u))_{n\in\N}$ is finitely supported, i.e.,
$\hat\gf_n(u)=0$ for all $n\in\N$ large enough. Since the
four-spectra  map $\hat\gf:\cL\to\ell^2(\N)$ is a real-analytic
bijection, the set $\mD$ is dense in $\cL$.

 Let $\gS(\N)$ denote the set of all diagonal operators $\sigma= \diag
(\s_1,\s_2,...)$ on $\ell^2(\N)$, where $\s_j\in \{\pm 1\}$; for
brevity, we write $\s=(\s_j)_{n\in\N}$. With componentwise
multiplication, $\gS(\N)$  is the so-called lamplighter group; see
\cite{CM17}.  We define the associated lamplighter map $ \hat\cU_\s$
by
\begin{equation}
\label{dj}
 \hat\cU_\s=\hat\gf^{-1} \ci \s \ci \hat\gf: \cL\to
\cL
\end{equation}
for each $\s\in\gS(\N)$. Note that $\hat\cU_\s$ maps $\mD$ into
itself for every $\s\in\gS(\N)$.   We also define the reflection
$\cR$  and reflection-type operators $\1_-, \cR_-$ acting on $\cL$
by
\[
\lb{rAq} (\cR u)(x)= u(1-x),\ \  x\in[0,1],\qq 1_- u= -u,  \qq
  \qq    \cR_-=-\cR.
\]

\begin{theorem}
\label{T2}

i) Each mapping $\hat\cU_\s: \cL\to \cL,  \s\in \gS$  is a
real-analytic  isomorphism of $\cL$ onto itself and  satisfies
\begin{equation}
\label{dUx}
\begin{aligned}
 \hat\cU_\s=\hat\cU_\s^{-1}, \qqq
  \hat\cU_\s\ci \hat\cU_{\s'}=\hat\cU_{\s\s'}=\hat\cU_{\s'}\ci
\hat\cU_{\s},\qqq \forall \qq \s, \s'\in \gS(\N),
\end{aligned}
\end{equation}
\begin{equation}
\label{dUq} \|\hat\cU_\s(u)\|=\|u\|\qqq \forall \ u\in\cL.
\end{equation}
\no ii) The mappings $\hat\cU_\s$ for  specific $\s\in\gS$ have the
forms:
\begin{equation}
\label{dU}
\begin{aligned}
\1_-=\hat\cU_\s,\qq \where \ \s=-I_{\ell^2},\qqq \ca \cR_-=\hat\cU_\s,\qq
\where \qq \s_{n}= (-1)^n\qqq \forall \ n\in \N
\\
\cR=\hat\cU_\s,\qq \where \qq \s_{n}= -(-1)^n\qq \forall \ n\in \N\ac.
\end{aligned}
\end{equation}
\no iii)   If  $\s=(\s_j)_{n\in \N}\in \gS(\N)$, then for each
 $n,j\in \N$ we have
 \begin{equation}
\label{U1} {\rm if} \ n=2j-1 \Rightarrow \ca (\hat\tau_j,
\hat\vr_j)=(\hat\varrho_j,\hat\t_j)\ci \hat\cU_\s, \ \ {\rm if}\qq
\s_n=-1
\\
(\hat\tau_j, \hat\vr_j)=(\hat\t_j,\hat\varrho_j)\ci \hat\cU_\s, \ \ {\rm
if} \qq \s_n=1 \ac,
\end{equation}
\begin{equation}
\label{U2} {\rm if} \ n=2j \Rightarrow \ca (\hat\m_j,
\hat\n_j)=(\hat\n_j,\hat\m_j)\ci \hat \cU_\s, \ \ {\rm if}\qq  \s_n=-1
\\
              (\hat\m_j, \hat\n_j)=(\hat\m_j,\hat\n_j)\ci \hat\cU_\s,
              \ \ {\rm if} \qq \s_n=1 \ac .
\end{equation}

\end{theorem}

\no {\bf Remark.} The mapping $\gf$ is nonlinear, but $\hat\cU_\s$
preserves the norm on $\cL$; see \er{dUq}. By \er{dU}, the map
$\hat\cU_\s$ takes a particularly simple form for certain choices of
$\s$.

To formulate the inverse problems, we follow P\"oschel and Trubowitz
\cite{PT87} and introduce the real norming constants $\gr_{n},
\gs_{n}$,  $\gt_{n}, \gu_{n}$ and the corresponding norming mappings
by
\[
\label{dnc}
\begin{aligned}
&  \hat\gr_0=\int_0^1u(x)dx=-\hat\gs_0,\qq  \hat\gr_n=-\log
|w(1)\F'(1,\hat\m_n)|,\qq \hat\gs_n=-\log |w(1)\vT(1,\hat\n_n)|,
\\
&\hat\gt_n=-\log |\hat\t_n w(1)\F(1,\hat\t_n)|, \qq  \hat\gu_n=-\log
|w(1)\vT'(1,\hat\vr_n)/\hat\vr_n|,
\end{aligned}
\]
$$
\begin{aligned}
& u\to \hat\gr =(\hat\gr_n )_0^\iy,\ \  u\to \hat\gs =(\hat\gs_n
)_0^\iy,\ \ u\to \hat\gt  =(\hat\gt_n )_1^\iy,\ \ u\to \hat\gu
=(\hat\gu_n )_1^\iy,
\end{aligned}
$$
and we define the sets $\gJ^o, \gJ^1, \gJ$ of all real, strictly
increasing sequences by
$$
\tes \gJ^o(\N)=\Big\{ s\!=\!(s_n)_{n\in \N}: 0<s_1<s_2<....., \qq
s_n\!=\!\mu_n^o\!+\breve{s}_{n\,}   ,\qqq \breve{s}=(
\breve{s}_{n\,})_{n\in \N}\!\in\!\ell^2(\N)     \Big\},
$$
$$
\tes \gJ^1(\N)=\Big\{ s\!=\!(s_n)_{n\in \N}: 0<s_1<s_2<....., \qq
s_n\!=\!\t_n^o\!+\breve{s}_{n\,},\qqq \breve{s}=(
\breve{s}_{n\,})_{n\in \N}\!\in\!\ell^2(\N)    \Big\},
$$
$$
\tes \gJ(\N)=\Big\{ t\!=\!(t_n)_{n\in \N}: 0<t_1<t_2<....., \qq
t_n\!={\pi n\/2}+\breve{t}_{n\,},\qqq \breve{t}=(
\breve{t}_{n\,})_{n\in \N}\!\in\!\ell^2(\N) \Big\}.
$$
The set $\gJ^o(\N)$ can be parameterized by $\ell^2(\N)$, although
it is not isomorphic to $\ell^2(\N)$ since its elements are
positive, strictly increasing sequences. The mapping $s=(s_n)_{n\in
\N}\lra \breve{s} $ is a natural coordinate map between $\gJ^o(\N)$
and some open convex subset $\breve{\gJ}^o(\N)=\Big\{
\breve{s}\!=\!(\breve{ s}_n)_{n\in \N}\in\!\ell^2:
...<\mu_1^o+\breve{s}_{1\,}<\mu_2^o+\breve{s}_{2\,}<..... \Big\} $
of $\ell^2(\N)$\,. Following  \cite{PT87} we identify $\gJ^o(\N)$
and $\breve{\gJ}^o(\N)$ using this mapping.  Below we refer to
$\breve{s}=\!(\breve{ s}_n)_{n\in \N}\in\!\ell^2(\N)$ as the
standard coordinate system on $\gJ^o(\N)$. As in \cite{PT87} this
identification allows us to work with $\gJ^o(\N)$ as though it were
an open convex subset of $\ell^2$. Analogous coordinate systems are
used on $\gJ^1(\N)$ and $\gJ(\N)$. Define the functions
$\cD_1,...,\cD_4$ by
$$
\begin{aligned}
\tes \cD_1(\l)=-\l \prod_1^\iy {\hat\m_n^2-\l^2\/(\pi n)^2},\ \
\cD_2(\l)=\l \prod_1^\iy {\hat\n_n^2-\l^2\/(\pi n)^2}, \ \
 \cD_3(\l)=\prod_1^\iy {\hat\t_n^2-\l^2\/(\t_n^o)^2},\ \
 \cD_4(\l)=\prod_1^\iy {\hat\vr_n^2-\l^2\/(\vr_n^o)^2}.
\end{aligned}
$$
Note that
\[
\label{det1}  \F(1,\cdot)=-{\cD_1\/\l w(1)},\qq
\F'(1,\cdot)={\cD_3\/w(1)},\qq \vT(1,\cdot)={\cD_4\/w(1)}, \qq
\vT'(1,\cdot)=-{\l\cD_2\/w(1)}.
\]
We now discuss the isomorphism of the one-spectrum maps augmented by
their norming maps.

\begin{theorem}
\label{T3}
 Each of the maps $\hat\m\ts (\pm\hat\gr),
\hat\n\ts(\pm\hat\gs)$, acting from $\cL$ to $\gJ^o(\N)\ts
\ell^2(\N_o)$, is a real-analytic bijection between $\cL$ and
$\gJ^o(\N)\times\ell^2(\N_o)$. Moreover, they are isomorphic and
satisfy
\[
\label{enm1} \begin{aligned}
\hat\m\ts \hat\gr =(\hat\n \ts \hat\gs
)\circ \1_- =(\hat\n \ts (-\hat\gs) )\circ \cR=(\hat\m \ts
(-\hat\gr) )\circ \cR_-.
\end{aligned}
\]
 If, in addition, $u,u'\in \cL$,  then the following trace formulas hold
\[
\lb{trb2}
\begin{aligned}
1-{e^{-2u_o}\/\|1/w\|^2}-u(1)
 =2\sum_{n\ge 1}\Big({e^{-\gr_n}\/|\cD_1'(\m_n)|}-1\Big),
\end{aligned}
\]
\[
\lb{trb3}
\begin{aligned}
1-{1\/\|1/w\|^2}+u(0)=2\sum_{n\ge
1}\Big({e^{\gr_n}\/|\cD_1'(\m_n)|}-1\Big),
\end{aligned}
\]
\[
\lb{trb2x}
\begin{aligned}
1-{e^{2u_o}\/\|w\|^2}+u(1)
 =2\sum_{n\ge 1}\Big({e^{-\gs_n}\/|\cD_1'(\n_n)|}-1\Big),
\end{aligned}
\]
\[
\lb{trb3x}
\begin{aligned}
1-{1\/\|1/w\|^2}-u(0)=2\sum_{n\ge
1}\Big({e^{\gs_n}\/|\cD_1'(\n_n)|}-1\Big),
\end{aligned}
\]
where the  series   converge absolutely.
\end{theorem}

We next consider the maps determined by mixed eigenvalues and their norming constants.

\begin{theorem}
\label{T4}

\no i)  Each of the maps $\hat\t\ts (\pm\hat\gt), \hat\vr \ts
(\pm\hat\gu ) $, acting from $\cL$ to $\gJ^1(\N)\ts \ell^2(\N)$, is
a real-analytic bijection between $\cL$ and
$\gJ^1(\N)\times\ell^2(\N)$. Moreover, they are isomorphic and
satisfy
\[
\label{enm2} \begin{aligned} \hat\t\ts \hat\gt =(\hat\vr \ts \hat\gu
)\circ \1_- =(\hat\t \ts (-\hat\gt) )\circ \cR=(\hat\vr \ts
(-\hat\gu) )\circ \cR_-.
\end{aligned}
\]
\no  ii) Let $u,u'\in \cL$.  Then the following identities hold
\[
\lb{trb}
\begin{aligned}
u(1)=2\sum_{n\ge 1}\Big({e^{-\gt_n}\/|\cD_3'(\t_n)|}-1\Big),\qq
 -u(1)=2\sum_{n\ge 1}\Big({e^{-\gu_n}\/|\cD_4'(\vr_n)|}-1\Big),
\\
u(0)=2\sum_{n\ge 1}\Big({e^{\gt_n}\/|\cD_3'(\t_n)|}-1\Big),\qq
 -u(0)= 2\sum_{n\ge 1}\Big({e^{\gu_n}\/|\cD_4'(\vr_n)|}-1\Big),
\end{aligned}
\]
where the  series   converge absolutely.
\end{theorem}

We now turn to the two-spectrum maps. Given two strictly increasing,
interlacing sequences of eigenvalues, we define the associated
two-spectra mapping. For example, for $\t=(\tau_{n})_{n\in \N}\in
\gJ^1$ and $\n=(\n_{n})_{n\in \N} \in \gJ^o$ satisfying $
...<\tau_{1}<\n_{1}<\tau_{2}<\n_{2}<..., $ the two-spectra mapping
$\t \star \n: \cL \to \gJ$ is given by
$$
(\t\star\n)_{2n-1}=\t_{n},\qquad (\t\star\n)_{2n}=\n_{n},\qquad
n\in\N.
$$
The other interlaced mappings use the same odd/even indexing.

\begin{theorem}
\label{T5}

 All two-spectrum maps $\hat\t\star \hat\m, \hat\varrho\star
\hat\n$, $\hat\varrho\star \hat\m$, and $\hat\t\star \hat\n$ acting
from $\cL$ to $\gJ(\N)$ are isomorphic, each  of them  is a RAB
between $\cL$ and $\gJ(\N)$ and they satisfy
\[
\lb{2sm}
\begin{aligned}
\hat\t\star \hat\m=(\hat\varrho\star \hat\n)\circ \1_-=(\hat\t\star
\hat\n)\circ \cR=(\hat\vr\star \hat\m)\circ \cR_-.
\end{aligned}
\]
 Let, in addition, $u,u'\in \cL$.  Then the following identities
 hold:
\[
\lb{asst2}
\begin{aligned}
1-{e^{-2u_o}\/\|1/w\|^2}=2\sum_{\z_n}\Big({1\/|\dot
\cD(\z_n)|}-1\Big),\qqq \cD=\cD_1\cD_3, \ \z=\t \star \m,
\\
1-{e^{2u_o}\/\|w\|^2}=2\sum_{\z_n}\Big({1\/|\dot
\cD(\z_n)|}-1\Big),\qqq \cD=\cD_2\cD_4, \ \z=\hat\varrho\star
\hat\n,
\end{aligned}
\]
where the  series   converge absolutely.

\end{theorem}

For $f,f',g,g'\in\cL$, define the formal symplectic form $ \tes
f\wedge g=\int _0^1 f(x)g'(x)dx. $ The following theorem is used to
prove the local invertibility of the maps under consideration.

\begin{theorem}  \lb{Tcv} Let $\pa\hat\n_n={\pa\hat\n_n\/\pa
u},\pa\hat\gs_{n}={\pa \hat\gs_n \/\pa u}$,.. .
 For any $n, j\in \N$, the following identities  hold:
\[
\lb{cv1}
\begin{aligned}
\pa\hat\gr_0\we \pa\hat\m_j=\pa\hat\m_n\we \pa\hat\m_j=0,\qqq
\pa\hat\gr_{n}\we \pa\hat\m_j=-\hat\m_j\d_{nj},\qqq
\pa\hat\gr_{n}\we \pa\hat\gr_{j}=0,
\\
\pa\hat\gs_0\we \pa\hat\n_j=\pa\hat\n_n\we \pa\hat\n_j=0,\qqq
\pa\hat\gs_{n}\we \pa\hat\n_j=-\hat\n_j\d_{nj}, \qqq
\pa\hat\gs_{n}\we \pa\hat\gs_{j}=0,
\\
\pa\hat\t_n\we \pa\hat\t_j=0,\qqq \pa\hat\gt_{n}\we
\pa\hat\t_j=-\hat\t_j\d_{nj}, \qqq \pa\hat\gt_{n}\we
\pa\hat\gt_{j}=0,
\\
\pa\hat\vr_n\we \pa\hat\vr_j=0,\qqq \pa\hat\gu_{n}\we
\pa\hat\vr_j=-\hat\vr_j\d_{nj}, \qqq \pa\hat\gu_{n}\we
\pa\hat\gu_{j}=0,
\end{aligned}
\]
and each of the sequences $\{ \pa\hat\m_n(u),
\pa\hat\gr_{n-1}(u)\}_{n\in \N}, \{ \pa\hat\t_n(u),
\pa\hat\gt_{n}(u)\}_{n\in \N},.. $, $u\in\cL$, is a basis for $\cL$.
\end{theorem}

\subsection{Replacing mappings}

{\bf } We now discuss a new type of inverse problem. Starting with
the Dirichlet mapping $v\to\m=(\mu_n)_{n\in\N}$, we replace some
$\mu_n$ by the corresponding Neumann eigenvalues $\nu_n$. This
yields a replacing mapping $\gc$; for example,
$\gc=(\mu_1,\nu_2,\nu_3,\mu_4,\mu_5,\ldots)$. The question is
whether this is a suitable one-spectra mapping. We consider such
{\it replacing} mappings on the finite interval. From Theorems
\ref{T2} and \ref{T4} we obtain:

\begin{corollary} \lb{Ter1}

 Let
$\Y_1$ and $\Y_2$ be subsets of $\N$. We define the replacing
mappings $u\to\z=(\z_n)_{n\in\N}$, $u\to\phi=(\phi_n)_{n\in\N}$,
and the operator $\s=(\s_n)_{n\in\1}\in \gS$ by
$$
\begin{aligned}
\z_n=\ca \vr_n, \   n\in\Y_1
\\
\t_n, \  n\notin\Y_1 \ac\!\!\!\!\!\!,
 \ \ \phi_n= \ca
\n_n, \  n\in\Y_2 \\
\m_n, \ n\notin\Y_2 \ac\!\!\!\!\!\!, \ \
\s_{2j-1}=\ca  -1 \  \ j\in \Y_1 \\
1  \  \ j\notin \Y_1&   \ac\!\!\!\!\!\!\!\!, \
\s_{2j}=\ca  -1,   & \  \ j\in \Y_2 \\
1 & \  \ j\notin \Y_2   \ac.
\end{aligned}
$$
Then $\z\star\phi:\cL\to\gJ$ is a RAB from $\cL$ onto $\gJ$ and
satisfies
\begin{equation}
\label{rtm} (\z\star \phi)\circ \cU_\s=\t\star \m.
\end{equation}
\end{corollary}

We now consider replacing mappings for a 2-periodic operator
$\I_{per}$ on $ L^2(0,2)$ with 2-periodic conditions $y(2)=y(0),\
y'(2)=y'(0)$, given by
$$
\I_{per}y=-w^{-2}(w^2y')',\qq w(x)=e^{\int_0^xu(t)dt},\qq  u\in
\cL^o=\{u\in \cL: \int_0^1udx=0\}.
$$
Here $u$ is 1-periodic and belongs to the real space $\cL^o$.  Then
the weight $w$ is smooth, 1-periodic, and $w(0)=w(1)$.   The
operator $\I_{per}$ has eigenfrequencies $\hat\l_0^+,
\hat\l^\pm_{n}, n\in \N$ which satisfy
$$
\begin{aligned}
& \hat\l_0^+=0<\hat\l^-_{1}\le \hat\l^+_{1}<.... \le \hat\l^+_{n-1}<
\hat\l^-_n\le \hat\l^+_{n}<...,
\\
& \hat\l^\pm_{n}=\pi n+o(1)\qqq  \as \qq n\to +\infty.
\end{aligned}
$$
The corresponding  eigenfrequencies $\hat\tau_n, \hat\varrho_n, $
and $\hat\mu_n, \hat\nu_n$ satisfy the known  relations
$$
\begin{aligned}
 \hat\tau_n, \hat\varrho_n\in (\hat\l^+_{n-1},\hat\l_{n}^-),\qqq  {\rm
and }\ \  \hat\mu_n, \hat\nu_n\in [\hat\l^-_n,\hat\l^+_{n}],\qqq
\forall \ n\in \N.
\end{aligned}
$$
Here the equality $\hat\l_n^-=\hat\l_n^+$ means that $\hat\l_n^-$ is
a double eigenfrequency.  The eigenfunctions corresponding to
$\hat\l_{n}^{\pm}$ have period 1 when $n$ is even and they are
antiperiodic, $y(x+1)=-y(x),\ x\in\R $, when $n$ is odd. The
eigenfrequencies $\hat\l_n^{\pm}$ have the asymptotics for every
fixed $d>1$:
\[
\lb{ape1} \hat\l_n^{\pm} =\pi n\pm |\int _0^1e^{i2\pi
nx}u(x)dx|+\ell^d(n),\  \ \ \ \ as \ \ \ \ n\to \iy ,
\]
see \cite{K00}, which gives the estimates of the gap lengths. The
Lyapunov function is defined  by
\[
\tes \D (\l,u)={1\over 2}(\F '(1,\l,u)+\vT (1,\l,u)),\qq (\l,u)\in
\C\ts \cL^o.
\]
We note that $\D (\hat\l_{n}^{\pm},u)=(-1)^n, \  n\geq 1$. The
lowest eigenfrequency  $\hat\l_0^+=0$ is simple, $\D (0,u)=1,$  and
the corresponding eigenfunction has period 1. For each $n\geq 1$,
there exists a unique point $\hat\l_n\in [\hat\l_n^-,\hat\l_n^+]$
such that $\dot \D(\hat\l_n,u)=0$, where here and below $\dot g={\pa
g\/\pa \l}$.

We now consider periodic inverse problems. First, we define the gap
mapping $u\to \hat\p=(\hat\p_n)_{n\in \N}$ acting from $\cL^o$ into
$ \ell^2(\N)\os \ell^2(\N)$ from \cite{K01}. The components
$\hat\p_n=(\hat\p_{1,n},\hat\p_{2,n})\in \R^2$ are constructed via
the periodic and Dirichlet  eigenfrequencies plus signs by
\begin{equation}
\label{gL1}
\begin{aligned}
 \textstyle    |\hat\p_n|= {1\/2}(\hat\l_n^+-\hat\l_n^-), \qqq
\hat\p_{1,n}={1\/2}(\hat\l_n^++\hat\l_n^-)-\hat \mu_n,\qq
\hat\p_{2,n}=\big||\hat\p_n|^2- \hat\p_{1,n}^2 \big|^{1\/2}\sign
\hat\gr_n,
\end{aligned}
\end{equation}
where $\hat\gr_n=-\log|w(1)\F'(1,\hat \mu_n)|$ and $\hat\p$ is a RAB
between $\mH $ and $\ell^2\os \ell^2$, see \cite{K01}.

For each set $\Y\ss \N$ we define the replacing gap mapping $u\to
\hat\P=(\hat\P_n)_{n\in \N}$ acting from $\cL^o$ into $
\ell^2(\N)\os \ell^2(\N)$, where the components
$\P_n=(\P_{1,n},\P_{2,n})\in\R^2$ are defined by
\[
\label{gP1}
\begin{aligned}
\textstyle   |\P_n|= {1\/2}(\hat\l_n^+-\hat\l_n^-), \ \textstyle
\P_{1,n}={1\/2}(\hat\l_n^++\hat\l_n^-)-\f_n,\qq
\P_{2,n}=\big||\P_n|^2- \P_{1,n}^2 \big|^{1\/2}\sign \e_n ,
\end{aligned}
\]
$$
\begin{aligned}
\f_n= \ca
\m_n, \  n\in\Y \\
\n_n, \ n\notin\Y \ac\!\!\!\!\!\!, \qq
\s_{n}=\ca  1, \  \ j\in \Y \\
-1,  \  \ j\notin \Y&   \ac\!\!\!\!\!\!\!\!, \
\qq \e_n=\ca\gr_n, \  n\in\Y \\
\gs_n, \ n\notin\Y \ac\!\!\!\!\!\!.
\end{aligned}
$$
Next, we consider the mapping $\hat h$ in terms of the local maxima
and minima of the Lyapunov function $\D(\l)$, or simply the MML map
$\hat h$. The Lyapunov function on the real line has local maxima
and minima at points $\hat\l_n\in [\hat\l_n^-,\hat\l_n^+]$ for all
$n\in \Z$, where $(-1)^n\D(\hat\l_n^\pm)=1$ and
$(-1)^n\D(\hat\l_n)\ge 1$. Define the corresponding mapping $\hat h:
\cL^o\to \ell^2(\N)\os\ell^2(\N)$ as $\hat h: u\to \hat h=(\hat
h_n)_{n\in \N}$  from \cite{K01}. The components $\hat h_n=(\hat
h_{1,n}, \hat h_{2,n})\in \R^2$ are constructed via the maxima and
minima of the Lyapunov function plus Dirichlet eigenfrequencies plus
signs by
\begin{equation}
\label{h75q}
\begin{aligned}
 \hat h_{1,n}=\Big||\hat h_n|^2-\hat h_{2,n}^2\Big|^{1\/2}{\rm sign} (\hat \l_n-\hat\mu_n),
 \qqq \hat h_{2,n}=\hat\gr_n.
 \end{aligned}
\end{equation}
The value $|\hat h_n|^2=\hat h_{1,n}^2+\hat h_{2,n}^2\ge 0$ is
uniquely defined by the equation $\ch |\hat h_n|=|\D(\hat \l_n)|\ge
1$. Recall that $(-1)^{n}\D(\hat\mu_n)=\ch \hat h_{2,n}$ for all
$n\in\Z$ and $|\hat h_n|\ge |\hat h_{2,n}|$, since $(-1)^n\D$ has
its maximum at $\hat\l_n$ on the segment $[\hat\l_n^-,\hat\l_n^+]$.
 Define the replacing mapping $\hbar: \cL^o\to \ell^2(\N)\os
\ell^2(\N)$ by $u\to \hbar=(\hbar_n)_{n\in \N}$, where the
components $\hbar_n=(\hbar_{1,n},\hbar_{2,n})\in\R^2$ are defined by
\begin{equation}
\label{h75x}
\begin{aligned}
 \hbar_{1,n}=\Big||\hbar_n|^2-\hbar_{2,n}^2\Big|^{1\/2}{\rm sign} (\hat \l_n-\f_n),
 \qqq \hbar_{2,n}=\ca\gr_n, \  n\in\Y \\
\gs_n, \ n\notin\Y \ac\!\!\!\!\!\!, \qq
\s_{n}=\ca  1, \  \ j\in \Y \\
-1,  \  \ j\notin \Y&   \ac\!\!\!\!\!  .
 \end{aligned}
\end{equation}
Recall that the mapping $\hat h:\cL^o\to \ell^2(\N)\os \ell^2(\N)$
is a RAB between $\cL^o$ and $\ell^2(\N)\os \ell^2(\N)$.

\begin{theorem}
\lb{Tghr} Let $\Y\ss\N$ be a set.  Each of the mappings $\P, \hbar$
acting from $\cL^o$ into $\ell^2(\N)\os \ell^2(\N)$ is a
real-analytic bijection between $\cL^o$ and $\ell^2(\N)\os
\ell^2(\N)$ and satisfies
\[
\lb{P1} \P\ci \cU_\s=\hat\p, \qqq \hbar\ci \cU_\s=\hat h.
\]

\end{theorem}

\subsection{Related works}
We briefly review known results in inverse spectral theory for
differential operators on the unit interval. These inverse problems
have been investigated by many authors, including Borg, Gel'fand,
Levitan, Marchenko, and Trubowitz; see the monographs \cite{L87},
\cite{M86}, \cite{PT87} and the references therein. We mention only
some important developments, focusing primarily on the {\it
characterization} problem. Borg obtained the first uniqueness result
for a two-spectra mapping. Marchenko \cite{M50} proved that  the
Dirichlet eigenvalues together with the normalizing constants
determine the potential uniquely. Gel'fand and Levitan \cite{GL51}
developed a fundamental method for reconstructing the potential via
their well-known integral equation. Independently, Krein developed a
different approach to this problem \cite{Kr51}.

At that time, a gap remained between the necessary and sufficient
conditions for inverse problems associated with fixed classes of
potentials. Marchenko and Ostrovski \cite{MO75} gave a complete
solution of the inverse problem in terms of two spectra; see also
\cite{LG64}. Trubowitz and his coauthors \cite{IT83}, \cite{IMT84},
\cite{PT87} proposed another approach based on analytic properties
of the map from potentials to spectral data and on explicit
transformations that change only a {\it finite} number of spectral
parameters (eigenvalues and norming constants). This approach was
further developed in \cite{CM93}, \cite{CM93x}, \cite{KC10} and
applied to other inverse problems with purely discrete spectra: (a)
periodic problems, see \cite{GT87}, \cite{K97}, \cite{K99}; (b)
perturbed harmonic oscillators, see \cite{MT81}, \cite{CKK04},
\cite{CK07}; (c) Sturm--Liouville problems with matrix-valued
potentials subject to Dirichlet boundary conditions on the unit
interval, see \cite{CK06}, \cite{CK09}; and (d) periodic Jacobi
operators see e.g.,  \cite{KL27} and the references therein.

Inverse problems for Zakharov--Shabat ( or shortly ZS) operators on
a finite interval are also well studied. Uniqueness and
reconstruction results were obtained in \cite{CG02}, \cite{GL66},
\cite{S70} ; see also the book \cite{LS91}. Explicit formulas for
solutions, based on the degenerate Gel'fand--Levitan equation, were
given in \cite{DK00} for the case in which finitely many spectral
data are perturbed. Misyura solved the inverse problem for the
two-spectra mapping $\t\star\m$, including the characterization
problem, in \cite{Mi78}, \cite{Mi79}. The proof is essentially the
same as that in \cite{MO75}. Uniqueness results were also
established for inverse problems with partial information on
potentials in \cite{H01}, \cite{MT02}. Trace formulas for ZS
operators were determined in \cite{LS91}, \cite{GG93}, \cite{ZK26}.

Many results are available for the periodic case; see, e.g.,
\cite{Mi78}, \cite{Mi79}, \cite{Mi80}, \cite{GG93}, \cite{K01},
\cite{K05}, \cite{K96} and the references therein. Misura solved the
inverse problem in terms of a conformal mapping, including the
characterization problem, in \cite{Mi78}, \cite{Mi79}. The proof is
essentially the same as that in \cite{MO75}. Korotyaev \cite{K01}
solved the inverse problems, including characterization and
stability estimates, in terms of the local maxima and minima of the
Lyapunov function on the real line. In \cite{K05}, he solved the
inverse problems in terms of gap lengths. The proof, including the
characterization, was based on the analytic method developed in
\cite{GT87}, \cite{K97}. In this approach, a priori (or stability)
estimates of the potential in terms of the spectral data from
\cite{K96} are crucial.

Many results are available for inverse problems  for weighted
operators on the unit interval. We mention some papers relevant for
our context. Andersson \cite{An88} showed that the mapping
$\hat\vr\ts \hat\m:\cL\to \gJ$ is a bijection. Moreover, he extended
the results of Hochstadt and Liebermann \cite{HL78} on inverse
problems with partial information on the potential to the case of
the weighted operator. In \cite{RS92} Rundell and Sacks  gave a
constructive algorithm for the inverse problem of the weighted
operator; they determined an unknown function $w$ from two spectra
$\hat\m_n, \hat\t_n$. In \cite{CM93}, \cite{CM93x}  Coleman and
McLaughlin provided  a solution to the inverse spectral problem for
 weighted operators with Dirichlet boundary conditions plus norming
constants, extending the results of the book \cite{PT87} for
Schr\"odinger operators with Dirichlet boundary conditions to the
impedance case.

We next turn to the periodic case. Klein and Korotyaev \cite{KK00}
gave  a comprehensive solution to the inverse problem for periodic
weighted operators in terms of gap lengths. Their work extends
results for periodic Schr\"odinger operators in \cite{GT84,GT87,K99}
to the impedance setting and establishes two-sided estimates of
$\|u\|$ in terms of the gap lengths. The analysis relies on the
conformal mapping theory for the quasimomentum developed in
\cite{K96,K98}. Korotyaev \cite{K00} gave a complete solution to the
inverse problem for periodic weighted operators in terms of the MML
map, extending the results of \cite{MO75,K97} to the impedance
setting.

 We conclude this overview with stability estimates, focusing on
  the sharp results available in the periodic case. Two-sided
estimates of a potential in terms of gap lengths (or parameters of
the Lyapunov function) were obtained in \cite{K96}, \cite{K98},
\cite{K00}, \cite{K05}, \cite{K06} using the conformal mapping
theory associated with quasimomentum. Various properties of the
relevant conformal mappings were established in \cite{MO75},
\cite{KK95}, \cite{K97m}. Recall that Hilbert \cite{H09} obtained
the first result on conformal mappings from multiply connected
domains onto domains with parallel slits.

Finally, we discuss isomorphic inverse problems. Korotyaev
\cite{K25}  studied such problems for Sturm--Liouville operators on
the unit interval and on the circle. Korotyaev and Leonova
\cite{KL27} considered the corresponding problems for Jacobi
operators, while Korotyaev and Zhang \cite{KZ26} treated
Zakharov--Shabat operators on the unit interval and on the circle.
We use these results below. In those works, four-spectra maps and
lamplighter maps were constructed and analyzed; these maps are
useful tools in the study of isomorphic inverse problems.

\section{The impedance equation on the unit interval \lb{Sec2}}
\setcounter{equation}{0}

\subsection{Fundamental solutions}
We study the fundamental solutions $\F(x,\l)$ and $\vT(x,\l)$ of the equation
\[
\lb{2e1} -w ^{-2}(w^2y')'= -y''-2uy'=\l^2 y, \ \ \l\in \C,
\]
under $\F (0,\l)=\vT'(0,\l)=0$ and $\F '(0,\l)=\vT (0,\l)=1$. They
satisfy the following integral equations:
\[
\lb{e2} \F(x,\l)=\F_0(x,\l)-\int_0^x\F_0(x-t,\l)2u(t)\F'(t,\l)dt,
\]
\[
\lb{e3} \vT(x,\l)=\vT_0(x,\l)-\int _0^x
\F_0(x-t,\l)2u(t)\vT'(t,\l)dt,
\]
where  $\F_0(x,\l)={\sin \l x\/\l}$ and $\vT_0(x,\l)=\cos\l x$. The
function $\F'(x,\l)$ satisfies
\[
\lb{e4} \F'(x,\l)=\cos \l x-\int_0^x \cos \l(x-t)2u(t)\F'(t,\l)dt.
\]
Successive approximation applied to \er{e4} gives
\[
\begin{aligned}
\lb{e5} & \F'(x,\l)={\sum}_{n\ge 0} \F_n'(x,\l),\qqq
&\F_{n+1}'(x,\l)= -\int_0^x \F_0'(x-t,\l) 2u(t)\F_n'(t,\l)dt,
\end{aligned}
\]
and then
\[
\begin{aligned}
\lb{e6}  \F={\sum}_{n\ge 0} \F_n,\qqq \F_{n+1}(x,\l)= -\int_0^x
\F_0(x-t,\l)2u(t)\F_n'(t,\l)dt.
\end{aligned}
\]
The same argument gives
\[
\begin{aligned}
\lb{e7} & \vT'={\sum}_{n\ge 0} \vT'_n,\qqq  \vT_{n+1}'(x,\l)=
-\int_0^x \F_0'(x-t,\l)2u(t)\vT_n'(t,\l)dt,
\\
&\vT={\sum}_{n\ge 0} \vT_n,\qqq \vT_{n+1}(x,\l)= -\int_0^x
\F_0(x-t,\l)2u(t)\vT_n'(t,\l)dt.
\end{aligned}
\]

\begin{lemma}
\lb{Te1}  Let $u\in \cL_\C$. Then the formal series for $\F(x,\l,u),
\F'(x,\l,u), \vT(x,\l,u)$, and $ \vT'(x,\l,u)$ given by
\er{e5}-\er{e7}  converge uniformly on bounded subsets of $[0,1]\ts
\C\ts \cL_\C$ to the unique solutions $\F(x,\l,u), \F'(x,\l,u),
\vT(x,\l,u)$, and $ \vT'(x,\l,u)$ of equation \er{e1}. Moreover,
each of the functions $\F(x,\l,u),\F'(x,\l,u)$, $\vT(x,\l,u)$, and
$\vT'(x,\l,u), x\in [0,1]$, is entire in $\l$ and for any integer
$n\ge 1$, the following estimates hold:
\[
\lb{e8}
\begin{aligned}
\rt\{ |\F_n'(x,\l,u)|, |\l\F_n(x,\l,u)|,|\vT_n(x,\l,u)|,
{|\vT_n'(x,\l,u)|\/|\l|} \rt\}\le {2^n\|u\|^n\/n!}\z^x,
\end{aligned}
\]
\[
\lb{e9} \max\{|\l|_1|\F (x,\l,u)|, |\F' (x,\l,u)|,|\vT (x,\l,u)|,
|\l^{-1}\vT'(x,\l,u)|\} \leq \z^x e^{2\|u\|},
\]
where $|\l|_1=\max\{1,|\l|\}$,  $\z=e^{|\Im \l|}$ and
\[
\begin{aligned}
\lb{e10} \lt \{ |\l|_1\big|\F(x,\l,u)-\F_0(x,\l,u)\big|,
|\F'(x,\l,u)-\F_0'(x,\l,u)|\rt\} \le
2\|u\|\z^x e^{2\|u\|},\\
\lt\{ |\l|_1|\vT(x,\l,u)-\vT_0(x,\l,u)|,\
 {|\vT'(x,\l,u)-\vT_0'(x,\l,u)|\/|\l| }   \rt\}\le 2\|u\|\z^x e^{2\|u\|}.
\end{aligned}
\]

\end{lemma}

\no {\bf Proof.} We prove the estimate for $\F'$; the proof for
$\vT'$ is analogous.  The standard iterations in equation \er{e4}
give
\[
\lb{Fu211}
\begin{aligned} \F_n'(x,\l)= \int_{D_n}f_n(x,s,\l)ds,
\qqq D_n=\{(s_j)_1^n\in \R^n: 0<s_n< ...<s_{2}<s_{1}<x\},
\\
f_n(x,s,\l)=\F_0'(s_n,\l)\prod_{j=1}^n \cos
\l(s_{j-1}-s_{j})2u(s_j),\qq s=(s_j)_1^n\in \R^n,\qq s_0=x.
\end{aligned}
\]
Substituting the estimate $|\F_0'(x,\l)|=|\cos \l x|\le \z^x$ into
\er{Fu211} gives
$$
\begin{aligned}
|\F_n'(x,\l)|\le \z^x 2^n\int_{D_n}|u(s_1)|\cdot ..\cdot
|u(s_n)|ds=\z^x \cdot{2^n\/n!}\lt(\int_0^x|u(t)|dt\rt)^n\le
{\z^x\/n!}(2\|u\|)^n,
\end{aligned}
$$
which yields \er{e8}. Thus, for each $x\ge0$, the series \er{e5}
converges  uniformly on bounded subsets of $\C\ts \cL_\C$. Using the
recurrence relation for $\F_{n+1}$, estimate \er{e8}, and standard
arguments, we obtain \er{e9}. Each term in the series
\er{e5}--\er{e6} is entire in $\l$, and hence so is the sum. Summing
the corresponding majorants yields the estimates \er{e10}.
 \BBox

 We now establish several basic properties of the fundamental solutions.

\begin{lemma}
\lb{Te2} For each $x\in [0,1]$ the functions $\F (x,\l,u)$ and $\vT
(x,\l,u)$ are entire on $\C\times \cL_\C$. Moreover, $\F$ and $\vT$
are analytic as maps from $\C \times \cL_\C$ into the Sobolev space
$\W_{2,\C}^2(0,1)$, and their derivatives with respect to $u$ have
the forms
\[
\lb{gF1} \tes {\pa \F (1,\l,u)\/\pa u(t)}=2\F '(t,\l,u)G(1,t,\l,u),
\]
\[
\lb{gF2} \tes {\pa \F '(1,\l,u)\/\pa u(t)}=2\F
'(t,\l,u)G_x(1,t,\l,u),
\]
\[
\lb{gF3} \tes {\pa \vT (1,\l,u)\/\pa u(t)}=2\vT
'(t,\l,u)G(1,t,\l,u),
\]
\[
\lb{gF4} \tes {\pa \vT '(1,\l,u)\/\pa u(t)}=2\vT
'(t,\l,u)G_x(1,t,\l,u),
\]
where
$$
  G(x,t,\l)=w(t)^2(\vT (x,\l)\F (t,\l)-\vT (t,\l)\F (x,\l)).
$$
If the sequence $u^{j}$ converges weakly to $u$ in $\cL_\C$
 as $j\to \iy$, then
 $$
 (\F, \vT, \F ', \vT') (x,\l,u^{j})\to (\F, \vT, \F ', \vT') (x,\l,u),
 $$
 uniformly on bounded subsets of $[0,1]\times \C$. Moreover, for any
fixed $d>1$,
\[
\F (x,\l,u)= {1\over \l w(x)}(\sin \l x+\int_0^x\sin
\l(2t-x)u(t)dt+\ell^{d}(n)),
\]
\[
\F'(x,\l,u)= {1\over w(x)}(\cos \l x-\int_0^x\cos
\l(2t-x)u(t)dt+\ell^{d}(n)),
\]
as $n\to \infty $, uniformly on bounded subsets of
$[0,1]\times\{|\l-\pi n|\leq \pi \}\times \cL_\C$.
\end{lemma}

\subsection{Properties of spectral data}
Define the Wronskian $\{\cdot,\cdot\}_w$ by
$$
\{f,g\}_w=w^2(fg'-f'g).
$$
 We have
\[
\lb{w}
\{\vT (x,\l,u),\F(x,\l,u) \}_w=1,\ \ \forall \qq  (x,\l,u)\in [0,1]\ts \C\ts
\cL_\C.
\]
We will use results on the Dirichlet eigenvalues $\m_n$ from
\cite{CM93}, \cite{CM93x}, \cite{KK00}, and \cite{K00}.

\begin{lemma}  \lb{Tmn}

\no i) Each function $\hat\m_n, n\geq 1,$ is compact and
 real analytic  on $\cL$. Its gradient is given by the formula
\[
\lb{gmn} {\pa \hat\m_n(u)\/\pa u(x)}= -{w^2(x)\/ 2\hat\m_n(u)}
{(\F^2(x,\hat\m_n(u),u))' \over \|\F (\cdot
,\hat\m_n(u),u)\|_{w}^2},\ \ \ \ \
\]
where
\[
\lb{gmn1} 2\hat\m_n(u)\|\F (\cdot ,\hat\m_n(u),u)\|_{w}^2= w^2(1)\F
'(1, \hat\m_n(u),u)\dot \F (1,\hat\m_n(u),u) >0.
\]
Moreover, for each fixed $d>1$, the following asymptotic estimates
hold:
\[
\lb{gmn2}
\hat\m_n(u)=\pi n - u_{sn} + \ell^d(n),
\]
\[
\lb{gmn3}
 {\pa \hat\m_n(u)\/\pa u(x)}=-\sin 2\pi nx + \ell^2(n),
\]
as $n\to \infty $, uniformly on $[0,1]\times \cB_\C(p, \ve_p)$ for
each fixed $p\in \cL$ and sufficiently small $\ve_p>0$.
\end{lemma}

We also use results on the norming constants $\hat\gr_n(\cdot ) $
from \cite{CM93}, \cite{CM93x}, \cite{KK00}, \cite{K00}.

\begin{lemma}  \lb{Thcn}
Each function   $\hat\gr_n=-\log |w(1)\F '(1, \hat\m_n(u), u)|,
n\geq 1$,  is compact and real analytic on $\cL$. Its gradient is
given by the formulas
\[
\lb{grn1}
  {\pa \hat\gr_n(u)\/\pa u(x)}=-1-{1\over \F '(1,\l,u)} \rt(\dot \F
'(1,\l,u) {\pa \hat\m_n(u)\/\pa u(x)}+{\pa \F '(1,\l,u)\/\pa
u(x)}\rt)\Big|_{\l=\hat\m_n(u)},
\]
and
\[
\lb{grn2}
  {\pa \hat\gr_n(u)\/\pa u}=-1-C_n{\pa \hat\m_n(u)\/\pa u}+a_n,\qqq
  C_n=(\dot\F'\vT+\dot\F\vT')(1,\m_n),
\]
where $a_n=2w^2\vp'(\cdot,\m_n,u)\vt (\cdot,\m_n,u)$. Moreover,  the
following estimates hold:
\[
\lb{grn3} \hat\gr_n(u)=u_{cn}+\ell^d(n),
\]
\[
\lb{grn4} {\pa \hat\gr_n(u)\/\pa u(x)}=\cos 2\pi nx+\ell^ 2(n),\ \ \
\]
as $n\to \infty $, uniformly on subsets of $[0,1]\times
\cB_\C(p,\ve_p)$ for each fixed $p\in \cL, d>1$,  and sufficiently
small $\ve_p>0$.
\end{lemma}

\no {\bf Proof.} We prove \er{grn2}; the remaining statements  were
established in \cite{KK00}, \cite{CM93}. Let
$\F_n(x)=\F(\cdot,\m_n(u),u), \vT_n(x)=\vT(x,\m_n,u)$.  From
\er{gF2} we have
$$
\begin{aligned}
{1\/\F_n'(1)}{\pa \F '(1,\l,u)\/\pa u}\Big|_{\l=\hat\m_n(u)}
=2w^2\F_n'\rt(\vT_n'(1)\F_n-\vT_n\F'(1)\rt) =\dot\F
(1,\m_n,u)\vT_n'(1){\pa \m_n\/\pa u}-a_n.
\end{aligned}
$$
Using the identities \er{grn1} and  $w^2( \vT\F' -\vT'\F)=1$ at
$x=1, \l=\m_n$, we obtain \er{grn2}.  \BBox


We will also use the following identities from \cite{CM93}:
\[
\lb{ft}
\F'(x,\l,-u)=w^2(x)\vT(x,\l,u),\ \ \ \ \ \ \ \F(x,\l,-u)=-{w^2
(x)\over \l^2}\vT '(x,\l,u),
\]
for all  $(x,\l,u)\in [0,1]\ts\C \ts\cL_\C$. The entire functions
$\F(1,\l)$, $\F'(1,\l)$, $\vT(1,\l)$, and $\vT'(1,\l)$  admit the
following Hadamard factorizations \er{det1}.

\begin{lemma}  \lb{Tsym}
Let $\cR u= u(1-\cdot),  \cR_-=-\cR$, and $\1_- u= -u $. Then
\[
\lb{sym1}
\begin{aligned}
(\hat\m, \hat\n,  \hat\t, \hat\vr)=& (\hat\n,\hat\m, \hat\vr,
\hat\t)\ci \1_-=(\hat\n, \hat\m,   \hat\t, \hat\vr)\ci \cR=(\hat\m,
\hat\n, \hat\vr, \hat\t)\ci \cR_-,
\end{aligned}
\]
\[
\lb{sym2}
\begin{aligned}
(\hat\gr, \hat\gs, \hat\gt,\hat\gu)=&(\hat\gs, \hat\gr,
\hat\gu,\hat\gt)\ci  \1_-=-(\hat\gs, \hat\gr, \hat\gt, \hat\gu)\ci
\cR=-(\hat\gr, \hat\gs, \hat\gu, \hat\gt)\ci \cR_-.
\end{aligned}
\]
\end{lemma}

\no {\bf Proof.} We first prove \er{sym1} for the eigenfrequencies.
From  \er{ft}, we obtain the identity $ \l^2\F(1,\l,-u)=-w^2 (1)\vT
'(1,\l,u)$, then $\hat\m_n(u)=\hat\n_n(-u)$, since they are zeros of
the corresponding functions. The remaining identities  for the
eigenfrequencies in \er{sym1} and for $\1_-$ follow by the same
argument. We next prove \er{sym2} for the norming constants.
 From \er{sym1} for eigenfrequencies  and \er{ft},   we have
$$
\begin{aligned}
e^{-\hat\gr_n(-u)}=
w(1,-u)|\F'(1,\hat\m_n(-u),-u)|=w(1,u)|\vT(1,\hat\n_n,u)|
=e^{-\hat\gs_n(u)}.
\end{aligned}
$$
The proofs for the remaining norming constants in \er{sym2} and for $\1_-$ are analogous.

Direct computation gives \er{sym1} for the eigenfrequencies and
$\cR$. We prove \er{sym2} for the norming constants  and $\cR$. Let
$u^\bu=\cR u$ and $\hat\gr_n^\bu =\hat\gr_n(u^\bu),
\hat\m_n=\hat\m_n(u),...$ for brevity. From \er{sym1} for the
eigenfrequencies  and $\cR$, we have $\hat\m_n^\bu=\n_n,
\hat\t_n^\bu=\hat\vr_n$. Then, using the Wronskian \er{w} and
\er{det1}, we obtain
$$
\begin{aligned}
e^{-\hat\gr_n^\bu}=w(1,u^\bu)|\F'(1,\hat\m_n^\bu,u^\bu)|=
w(1,u)|\F'(1,\hat\n_n,u)|=1/ [w(1,u)|\vT(1,\hat\n_n,u)|]=
e^{\hat\gs_n},
\end{aligned}
$$
since by \er{det1} we have $\F'(1,\l,u^\bu)=\F'(1,\l,u)$. The proof
for the other cases is similar. \BBox

We define the space $\cL_{od}$ of odd functions and the space
$\cL^o$
$$ \cL_{od}=\big\{u\in \cL: u(1-x)=-u(x), \qq
x\in(0,1)\big\}\ss \cL^o:=\{u\in \cL: \int_0^1u(t)dt=0\}.
$$
We recall the results of Coleman and McLaughlin from \cite{CM93},
\cite{CM93x};  see also \cite{An88}.

\begin{theorem}  \lb{TCM}
 i) The mapping $\hat\m\ts \hat\gr$ from $\cL$ to
$\gJ^o(\N)\ts \ell^2(\N_o)$ is a real-analytic bijection between $\cL$ and
$\gJ^o(\N)\times\ell^2(\N_o)$, where $\N_o=\N\cup \{0\}$.

\no  ii) The mapping $\hat\n\ts \hat\gs$ from $\cL$ to
$\gJ^o(\N)\ts \ell^2(\N_o)$ is a real-analytic bijection between $\cL$ and
$\gJ^o(\N)\times\ell^2(\N_o)$.

\no  iii) The mapping $\hat\m$ from $\cL_{od}$ into $\gJ^o(\N)$ is a
RAB between $\cL_{od}$ and $\gJ^o(\N)$.
\end{theorem}

\subsection{Periodic inverse problems}

We consider periodic inverse problems and present results about
$\hat \p$ (defined by \er{gL1}) from \cite{KK00} and  about $\hat h$
(defined by \er{h75q}) from \cite{K00}.

\begin{theorem}
\lb{Tgh} i) The mapping $\hat\p:\cL^o\to \ell^2(\N)\os \ell^2(\N)$
is a real-analytic bijection between $\cL^o$ and $\ell^2(\N)\os \ell^2(\N)$ and
\[
\lb{epu}
 ||\hat\p(u)|| \leq ||u|| \leq 4 ||\hat\p(u)|| (1+2 ||\hat\p(u)||),  \ \ \ \
 u \in \cL^o.
\]
Moreover,  the following asymptotic estimates hold:
\begin{equation}
\label{aspm}
\begin{aligned}
& \p_n(u)=(u_{nc},u_{ns}) +\ell^d(n),
\\
{\pa\p_n\/\pa u(x)}= &(\cos 2\pi nx, \sin 2\pi nx) +\ell^ 2(n),
 \end{aligned}
\end{equation}
where $ u_{nc}=\int_0^1u(x)\cos 2\pi nx dx, \
v_{ns}=\int_0^1u(x)\sin 2\pi nx dx, $ as $n\to \infty$, uniformly on
$[0,1]\ts \cB_\C(p,\ve_p)$ for each fixed $p \in \cL^o$, $d>1$, and
sufficiently small $\ve_p>0$.

\no
ii) The mapping $\hat h:\cL^o\to \ell^2(\N)\os \ell^2(\N)$ is a RAB
between $\cL^o$ and $\ell^2(\N)\os \ell^2(\N)$.
\end{theorem}

We now consider the case of odd functions $u\in\cL_{od}$.

\begin{lemma}
\lb{Te4}  Let $u\in\cL_{od}$. Then the Lyapunov function $\D$ and
the norming mappings satisfy
\[
\lb{e11} \D=\F'(1,\cdot)=\vT(1,\cdot),
\]
\[
\lb{e12} \gr(u)=\gs(u)=0.
 \]
If $\l\ge 0$, then
\[
\lb{e13} \D^2(\l)=1  \qqq \Leftrightarrow    \qqq  \F(1,\l)=0 \qq \
or \qq \vT'(1,\l)=0.
\]
Moreover, the Dirichlet and Neumann eigenfrequencies form the
endpoints of the gaps $\g_n:= [\l^-_n,\l^+_{n}]$:
\[
\lb{GN} \g_n=(\mu_n,\nu_n) \qqq \text{or} \qqq
\g_n=(\nu_n,\mu_n), \qq \forall \  n\in\N.
\]
\end{lemma}

\no {\bf Proof.} For weighted operators, the proof follows the
standard  arguments used for Schr\"odinger operators; see, e.g.,
\cite{GT87,PT87}. We omit the details. \BBox

We formulate the key result of the direct method, proved in \cite{KK97},
incorporating a necessary modification from \cite{K01}.

\begin{theorem} \label{Tfa2}
Let $H, K$ be real separable Hilbert spaces equipped with norms
$\|\cdot \|, \|\cdot \|_1$, respectively. Suppose that a map $f: H
\to K$ satisfies the following conditions:

\no i) $f$ is real analytic,

\no ii) the derivative $f'(v)$ has an inverse for all $v\in H$,

\no iii) there is a nondecreasing function $\x : [0, \iy ) \to [0,
\iy ), \x (0)=0,$ such that $\|v\|\leq \x (\|f(v)\|_1)$  for all
$v\in H$,

\no iv) there exists a basis $\{e_n\}_{n\in \Z}$ of $K$ such that
each map  $(f(\cdot ), e_n)_1: H \to \R, n\in \Z$,  is compact,

\no v) for each $C>0$, the set $\{v\in H: \sum_{n\in \Z}
(1+n^2)(f(v), e_n)_1^2\le C \}$ is compact.

\no Then $f$ is a real-analytic bijection between $H$ and $K$.
\end{theorem}

We also need the following result on the derivative.


\begin{theorem} \label{Tfa3q}
Let $H$ and $K$ be real separable Hilbert spaces equipped with the
norms $\|\cdot\|$ and $\|\cdot\|_1$, respectively. Let $K=K_1\os
K_2$, and write $f=(f_1,f_2)$, where $f_j:H\to K_j$, $j=1,2$.
Suppose that $f:H\to K$ is real analytic and $f_2(u)=0$ for every
$u\in H_1$, where $H_1$ is a subspace of $H$. If $\|f'(u)h\|>0$ for
every $(u,h)\in H_1\ts H$ with $h\ne0$, then $\|f_1'(u)h_1\|>0$ for
every $u,h_1\in H_1$ with $h_1\ne0$.

\end{theorem}

If we consider $u\in\cL_{od}$, then by \er{GN} we
have
\[
\lb{psc}
\p_n(u)=(0,\p_{sn}(u)),\qqq \p(u)=(0,\p_{(s)}(u)),\qqq \p_{(s)}(u)=(\p_{sn}(u))_1^\iy.
\]

\begin{theorem}
\lb{Tps}  The mapping $\hat\p_{(s)}:\cL_{od}\to \ell^2(\N)$ is a RAB
between $\cL_{od}$ and $\ell^2(\N)$.

\end{theorem}

\no {\bf Proof.} To prove Theorem \ref{Tgh} about the mapping
$\hat\p:\cL^o\to \ell^2(\N)\os \ell^2(\N)$,  we use Theorem
\ref{Tfa2}. We prove that the map $\hat\p$ satisfies all conditions
in Theorem \ref{Tfa2}. Thus, the mapping $\hat\p:\cL^o\to
\ell^2(\N)\os \ell^2(\N)$ is a real-analytic bijection between
$\cL_{od}$ and $\ell^2(\N)\os \ell^2(\N)$. The mapping $\hat\p$ has
the form
$$
 \p=(\p_{(c)},\p_{(s)}),\qqq \p_{(s)}=(\p_{sn})_1^\iy,\qqq  \p_{(s)}=(\p_{sn})_1^\iy.
$$
Lemma \ref{Te4} gives the following identity for each $(n,u)\in\N\ts \cL_{od}$:
$$
\tes \hat\p_{sn}(u)={1\/2}(\l_n^-+\l_n^+)-\m_n={1\/2}(\n_n-\m_n)\qq
\Rightarrow \qq \p_{cn}(u)=0,
$$
since $|\hat\p_n|=|\g_n|/2=|\n_n-\m_n|/2$. Thus, the mapping
$\hat\p=(\hat\p_{(c)},\hat\p_{(s)})$  is such that $\p_{(c)}(u)=0$
for every $u\in \cL_{od}$. Thus the mapping
$\hat\p=(\hat\p_{(c)},\hat\p_{(s)})$ satisfies all conditions except
ii)  in Theorem \ref{Tfa2}. To show ii), we use asymptotics
obtaining ${\hat\pa\p_{sn}\/\pa u(x)}=\sin 2\pi nx +\ell^ 2(n)$.
Then the operator ${\hat\pa\p_{sn}\/\pa u}$ is a Fredholm operator.
This asymptotic formula and Theorem \ref{Tfa3} imply that
${\hat\pa\p_{sn}\/\pa }$ is invertible, so condition (ii) holds.
Theorem \ref{Tfa2} therefore implies that the mapping
$\hat\p_{(s)}:\cL^o\to \ell^2(\N)\os \ell^2(\N)$ is a RAB between
$\cL^o$ and $\ell^2(\N)\os \ell^2(\N)$. \BBox

\subsection{Odd extensions}
We define the space $\wt\cL_{od}$ of odd functions on the interval $[0,2]$  by
$$
\wt\cL_{od}=\big\{u\in L^2([0,2],\R): u(2-x)=-u(x), \qq
x\in(0,2)\big\}.
$$
For  $u\in\cL$, we define the odd extension $\cE :u\to \wt u$ acting
from  $\cL$ into $\wt\cL_{od}$ and the corresponding weight $\wt w$
by
\[
\lb{od1}
\begin{aligned}
\wt w(x)=e^{\int_0^x\wt u(t)dt},\qqq
 u\to \cE u=\wt u, \qq \ca \wt u(x)=u(x), & \qq 0<x<1\\
 \wt u(x)=-u(2-x), &\qq 1<x<2\ac.
 \end{aligned}
\]
The odd extension $u\mapsto\wt u$ from $\cL$ to $\wt\cL_{od}$
ensures that $\wt w$ extends evenly from $[0,1]$ to $[0,2]$. Moreover,
$\wt w'\in L^2(0,2)$ and $\wt w(0)=\wt w(2)=1$. The function $\wt w$ has a 2-periodic extension
from $[0,2]$ onto the real line, denoted also by $\wt w$, where $\wt
w'\in L_{loc}^2(\R)$.
 The weight $w$ is even if and only if its logarithmic derivative
$u={w'\/w}$ is odd.

We now consider the weighted operators on the interval $[0,2]$ under
Dirichlet and Neumann boundary conditions given by
$$
\begin{aligned}
 \wt \I_{11}y=-\wt w^{-2}(\wt w^2f')',\qqq y(0)=  y(2)=0, \qq \{\wt\m_n, n\in \N\} \ Dirichlet,
\\
\wt \I_{22}y=-\wt w^{-2}(\wt w^2f')',\qqq y'(0)=  y'(2)=0,  \qq
\{\wt\n_n, n\in \N_o\} \ Neumann.
\end{aligned}
$$
Let $\wt \mu_n=\m_n(\wt u)$ and $\wt \nu_n=\n_n(\wt u), n\in\N$, be
the Dirichlet and Neumann eigenfrequencies, respectively.

We now consider the operator $\wt \I_{per}$ on $[0,4]$, under 4-periodic conditions, given by
$$
\wt \I_{per}y=-\wt w^{-2}(\wt w^2y')'.
$$
  The operator  $\wt \I_{per} $ has
eigenfrequencies $\wt\l_0^+=0, \wt\l^\pm_{n}, n\in \N$ which satisfy
$$
\begin{aligned}
& \wt\l_0^+=0<\wt\l^-_{1}\le \wt\l^+_{1}<.... \le \wt\l^+_{n-1}<
\wt\l^-_n\le\wt\l^+_{n}<...,
\\
& \wt\l^\pm_{n}={\pi n\/2}+o(1)\qqq  \as \qq n\to \pm\infty.
\end{aligned}
$$
The eigenfrequencies  $\wt\mu_n, \wt\nu_n$ satisfy the known
relations $\wt\mu_n, \wt \nu_n\in \wt \g_n:=
[\wt\l^-_n,\wt\l^+_{n}]$ for all $ n\in \N$.

\begin{lemma} \lb{Tet}
Let $\cE:\cL\to\wt\cL_{od}$ be the odd extension operator. Then the
Dirichlet eigenfrequencies $\wt \m_{n}$, the Neumann
eigenfrequencies $\wt \n_n$, and the 4-periodic eigenfrequencies
$\wt \l_n^\pm$ satisfy
\[
\lb{Ev1} (\wt \m_{2n-1},\wt \m_{2n},\wt \n_{2n-1},\wt
\n_{2n})\circ\cE=(\t_n,\m_n,\vr_n,\n_n),
\]
\[
\lb{Ev4} \left\{
\begin{aligned}
&\{\wt \l_{2n-1}^-,\wt
\l_{2n-1}^+\}\circ\cE=\{\vr_{n},\t_{n}\}\circ\cR
=\{\vr_{n},\t_{n}\}\circ\cR_- \\
&\{\wt \l_{2n}^-,\wt \l_{2n}^+\}\circ\cE=\{\m_{n},\n_{n}\}\circ\cR
=\{\m_{n},\n_{n}\}\circ\cR_-
\end{aligned}
\right.   ,
\]
for all $n\in\N$, where $\{\x,\z\}$ denotes a set of two points $\x,
\z\in \R$.
\end{lemma}

\no {\bf{Proof.}} For weighted operators, the proof follows the
argument  for Schr\"odinger operators in \cite{K25,K19}. We omit the
details. \BBox

\section{Generic Zakharov--Shabat operators  \lb{Sec3}}
\setcounter{equation}{0}

\subsection{ZS operators}
We begin with some notational conventions. A vector $h=(h_n)_1^d\in
\C^d$ has the Euclidean norm $|h|^2=\sum_1^d|h_n|^2$, while a $d\ts
d$ matrix $A$ has the operator norm given by $|A|=\sup_{|h|=1}
|Ah|$. Note that $|A|^2\le \Tr A^*A$.
\\
$\bu$  We define the space $\M^{n,m}$ of all $n\ts m$ complex
matrices and let $\M^{d}=\M^{d,d}$.
\\
$\bu$ For any matrices $A, B\in \M^{d}$, the following identities
hold:
\[
\lb{AB}
 \Tr AB=\Tr BA, \ \ \ \ \ \ \ \ \ol{\Tr A}=\Tr A^*.
\]
\no $\bu$ If $A\in \M^d$, then the following identity holds:
\[
\lb{Das}\tes  \det (I+A)=\exp \Big(\Tr A-\Tr {A^2\/2}+\Tr
{A^3\/3}+..\Big)\ \ \as \qq \|A\|<1.
\]
Recall that $J= \ma 0&1\\-1&0\am,\ J_1= \ma 1&0\\0&-1\am,\   J_2= \ma
0&1\\1&0\am, $ and let $V= \ma v_1&v_2\\v_2&-v_1\am$.
We will use the simple identities  for $J, J_1, J_2$ and all
$(\l,v)\in\C\ts \mH_\C$:
\[
\lb{j1}
  J^2=-\1_2, \ \ \ J_1J_2=J,\ \ \ JJ_1=-J_2,\ \ \ JJ_2=J_1,
\]
\[
\lb{j2} e^{\l J}=\1_2\cos \l +J\sin \l,
\]
\[
\lb{j3} JV=-VJ,\qqq e^{\l J} V=Ve^{-\l J}.
\]
We consider the ZS operators $H_{11}, H_{22}$ on the interval
$[0,1]$ under Dirichlet and Neumann boundary conditions; their
eigenvalues are $\m_n, \n_n, n\in \Z$:
\begin{equation}
\label{dn}
\begin{aligned}
&   H_{11}f=Jf'+Vf,\qqq   f_1(0)= \textstyle f_1(1)=0, \qq
\{{\rm eigenvalues}\ \m_n, n\in \Z\} \ Dirichlet
\\
&  H_{22}f=Jf'+Vf,\qqq  f_2(0)=\textstyle f_2(1)=0,  \qq \{{\rm
eigenvalues}\ \n_n, n\in \Z\} \ Neumann
\end{aligned}\ \ \ ,
\end{equation}
where $f=(f_1,f_2)^\top$ is the vector function and under the
so-called mixed boundary conditions:
\begin{equation}
\label{mc}
\begin{aligned}
&  H_{12}f=Jf'+Vf,\qqq   f_1(0)=\textstyle f_2(1)=0, \qq \{{\rm
eigenvalues}\ \t_n, n\in \Z\} \ (mixed, \ 1 \ type)
\\
& H_{21}f=Jf'+Vf,\qqq  f_2(0)=\textstyle f_1(1)=0, \qq \{{\rm
eigenvalues}\ \vr_n, n\in \Z\} \ (mixed, \ 2  \ type).
\end{aligned}
\end{equation}
We assume that $V= \ma v_1&v_2\\v_2&-v_1\am$, where the vector
$v=(v_1,v_2)^\top$ belongs to the real Hilbert space
 $\mH=\cL\os \cL$,  equipped with the norm $\|v\|^2=\int_0^1 (v_1^2+v_2^2)dx$.
Let $\mu_n$ and $\nu_n, n\in \Z$ be the eigenvalues of the Dirichlet
and Neumann problems respectively. Let $\tau_n$ and $\varrho_n, n\in
\Z$ be the eigenvalues of the first and second problems,
respectively, with mixed boundary conditions \er{mc}, which we call
mixed eigenfrequencies.  All these eigenvalues are simple and
satisfy
$$
\begin{aligned}
& ......<\ol {\tau_1, \varrho_1}<\ol {\mu_1,\nu_1}<\ol {\tau_2,
\varrho_2}< \ol {\mu_2,\nu_2}<...,
\\
& \nu_n,\mu_n=\mu_n^o+o(1),\qq \tau_n, \varrho_n=\tau_n^o+o(1)\qq
\as \ n\to \pm \infty,
\end{aligned}
$$
where $\ol {u,v}$ denotes $\min \{u,v\}\le \max \{u,v\}$ for
shortness, and $\nu_n^o=\mu_n^o=\pi n$ and $
\tau_n^o=\varrho_n^o=\pi (n-{1\/2}), n\in \Z$, are the corresponding
unperturbed eigenvalues. We introduce the fundamental solutions
(vector functions) $\vt =(\vt_1, \vt_2)^\top$ and $\vp =(\vp_1,
\vp_2)^\top$ of the equation $Jf'+Vf=\l f $,  under the conditions
$\vt(0,\l)=(1, 0)^\top$ and $ \vp (0,\l)=(0,1)^\top$. In the free
case $v=0$ the fundamental solutions (vector functions) $\vt^o
=(\vt_1^o, \vt_2^o)^\top$ and $\vp^o =(\vp_1^o, \vp_2^o)^\top$  are
given by
$$
\vt^o =\ma \vt_1^o\\ \vt_2^o\am=\ma \cos \l x\\ \sin \l x \am,\qq \vp^o =
\ma \vp_1^o\\ \vp_2^o\am=\ma -\sin \l x\\
\cos \l x\am.
$$

\begin{lemma}  \lb{T21}
For each $(\l,v)\in\C\ts\mH_\C$, there exists a unique solution
$y(x,\l,v)$ of equation $Jy'+Vy=\l y $  under the condition
$y|_{x=0}=\1_2$. For each $x\in[0,1]$, the function $y(x,\l,v)$ is
entire on $\C\times \mH_\C$ and satisfies
\[
\lb{ey21}
|y(x,\l,v)|\leq  \z^x  e^{ \|v\|_\C},
\]
where $\z=e^{|\Im \l|}$.
Moreover, if a sequence $v^{(s)}$ converges weakly to $v$ in
$\mH_\C$ as $s\to\iy$, then $y(x,\l,v^{(s)})\to y(x,\l,v)$ uniformly
on bounded subsets of $[0,1]\times \C$.
\end{lemma}

The eigenvalues $\m_n, \t_n$ and $\n_n, \vr_n$, $n\in \Z$, are the
zeros of the functions $\vp_1(1,\l), \vp_2(1,\l)$ and $\vt_2(1,\l)$,
$\vt_1(1,\l)$, respectively. The functions $\textstyle \vp_j(1,\l)$
and $\vt_j(1,\l)$, $j=1,2$, are entire and admit the following
Hadamard factorizations
\[
\lb{FS}
\begin{aligned}
&\vp_1(1,\l)=(\m_0-\l) \ {\rm v.p.}{\prod_{n\in \Z,n\ne0}}
{\mu_n-\l\/\mu_n^o}, \qq \vp_2(1,\l)=  {\rm v.p.}\prod_{n\in
\Z}{\t_n-\l\/\t_n^o},
\\
&\vt_1(1,\l)={\rm v.p.}\prod_{n\in \Z}{\vr_n-\l\/\vr_n^o},
 \qq \vt_2(1,\l)=(\n_0-\l) \ {\rm v.p.}{\prod_{n\in \Z,n\ne0}} {\nu_n-\l\/\nu_n^o},
\end{aligned}
\]
where the products converge uniformly in compact sets on the complex
plane.

We define the sets $\gJ^o(\Z), \gJ^1(\Z), \gJ(\Z)$  of all real,
strictly increasing sequences by
$$
\tes \gJ^o(\Z)=\Big\{ s\!=\!(s_n)_{n\in \Z}: ....<s_1<s_2<....., \ \
s_n\!=\!\pi n\!+\breve{s}_{n\,},\qq \breve{s}=(
\breve{s}_{n\,})_{n\in \Z}\!\in\!\ell^2(\Z)     \Big\},
$$
$$
\tes \gJ^1(\Z)=\Big\{ s\!=\!(s_n)_{n\in \Z}: ....<s_1<s_2<....., \qq
s_n\!=\!\!\pi (n-{1\/2})\!+\breve{s}_{n\,},\  \ \breve{s}=(
\breve{s}_{n\,})_{n\in \Z}\!\in\!\ell^2(\Z)     \Big\},
$$
$$
\tes \gJ(\Z)=\Big\{ t\!=\!(t_n)_{n\in \Z}: ...<t_1<t_2<....., \qq
t_n\!={\pi n\/2}+\breve{t}_{n\,},\ \ \breve{t}=(
\breve{t}_{n\,})_{n\in \Z}\!\in\!\ell^2(\Z) \Big\}.
$$
We introduce the one-spectrum maps $\mu$ and $\nu$ from $\mH$ to
$\gJ^o$, $\t$ and $\vr$ from $\mH$ to $\gJ^1$ by
$$
\begin{aligned}
v\to \mu=(\mu_n)_{n\in \Z},\ \qq  v\to \nu=(\nu_n)_{n\in \Z}, \qq
 v\to \t=(\tau_n)_{n\in \Z},\ \qq v\to \vr=(\vr_n)_{n\in \Z}.
 \end{aligned}
$$
 Given two one-spectrum maps whose spectral sequences are strictly
increasing and interlacing, we construct the corresponding standard
two-spectrum map. For example, for $\t=(\t_n)_{n\in\Z}\in \gJ^1$ and
$\m=(\m_n)_{n\in\Z}\in \gJ^o$ such that
$...<\t_1<\m_1<\t_2<\m_2<...$, we define a two-spectrum map $\t
\star \m$ from $\mH$ to $\gJ$ as
$$
v\to \tau \star \mu=(....,\tau_1,\mu_1,\tau_2,\mu_2,....).
$$
We now define the real normalizing constants $\ga_n , \gb_n $,
$\gc_n , \gd_n , n\in \Z$, for the corresponding eigenvalues $\m_n,
\n_n, \t_n, \vr_n$, respectively and the corresponding {\it
normalizing } mappings by
\begin{equation}
\label{mnc1}
\begin{aligned}
& \tes e^{-\ga_n}= \|\vp(\cdot,\mu_n)\|^2, \
e^{-\gb_n}=\|\vt(\cdot,\nu_n)\|^2, \
e^{-\gc_n}=\|\vp(\cdot,\t_n)\|^2,\  e^{-\gd_n}=
\|\vt(\cdot,\vr_n)\|^2,
\\
& v\to \ga =(\ga_n )_{n\in \Z},\   v\to \gb =(\gb_n )_{n\in \Z},\
v\to \gc  =(\gc_n )_{n\in \Z},\   v\to \gd   =(\gd_n )_{n\in \Z}.
\end{aligned}
\end{equation}
We define the real norming constants $\gr_{n}, \gs_{n}$, $\gt_{n},
\gu_{n}$ and corresponding {\it norming } mappings by
$$
\begin{aligned}
& \gr_n=-\ln |\vp_2(1,\m_n)|, \  \gs_n=-\ln |\vt_1(1,\n_n)|, \
  \gt_n=-\ln |\vp_1(1,\t_n)|, \  \gu_n=-\ln |\vt_2(1,\vr_n)|,
 \\
& v\to \gr=(\gr_n )_{n\in \Z},\qq  v\to \gs=(\gs_n )_{n\in \Z},\qq
  v\to \gt=(\gt_n )_{n\in \Z},\qq  v\to \gu=(\gu_n )_{n\in \Z}.
\end{aligned}
$$
Note that $\ga(0)=\gb(0)=\gc(0)=\gd(0)=0$. The normalizing constants
$\ga_n$, $\gb_n$, $\gc_n$, and $\gd_n$ can be expressed in terms of
the norming constants $\gr_n$, $\gs_n$, $\gt_n$, and $\gu_n$,
$n\in\Z$, as follows:
\begin{equation}
\label{ss1q}
\begin{aligned}
\tes
& \|\vp(\cdot,\mu_n)\|^2=-\dot \vp _1(1, \m_n)\vp_2(1,\m_n),
\qqq
&  \|\vt(\cdot,\n_n)\|^2=\dot \vt_2(1,\n_n)\vt_1(1,\n_n),
\end{aligned}
\end{equation}
\begin{equation}
\label{ss2}
\begin{aligned}
\|\vp(\cdot,\t_n)\|^2=-\dot \vp_2(1, \t_n)\vp_1(1,\t_n),
\qqq
\|\vt(\cdot,\vr_n)\|^2=\dot \vt_1(1,\vr_n)\vt_2(1,\vr_n),
\end{aligned}
\end{equation}
where $\dot u={\pa u\/\pa\l}$ and
$$
(-1)^n\vp_2(1,\m_n)>0,\ \ (-1)^n\vt_1(1,\n_n)>0,\ \ (-1)^n\vp_1(1,\t_n)>0,
 \ \ (-1)^{n+1}\vt_2(1,\vr_n)>0.
$$

We now define the functions
$$
(a,b)_j:= (a,J_jb),\ \ \ a,b\in \R^2 , \ \  j=0,1,2,\qq J_0:=J.
$$
Introduce the Fourier transformation $\mF : \mH_\C\to \ell^2_\C\os
\ell^2_\C \ $ by the formulas   $\mF v=(\mF_n v)_{n\in \Z}$, where
the components $\mF_n v$ have the forms
$$
 \mF_n v= \!\!\ma v_{1n}\\  v_{2n} \am =\!\!\int_0^1 \!\!
e^{2\pi nxJ}v(x)dx=\!\! \ma v_{1(nc)}+v_{2(ns)}\\ v_{2(nc)}-
v_{1(ns)} \am, \ \ v=\!\!\ma v_{1}\\  v_{2} \am =\sum_{n\in \Z}
e^{-2\pi nxJ}\mF_n v,
$$
$$
v_{j(nc)}=\int_0^1v_j(x)\cos 2\pi nx dx, \qqq
v_{j(ns)}=\int_0^1v_j(x)\sin 2\pi nx dx, \qqq  j=1,2.
$$

We recall the following results on the Dirichlet eigenvalues $\m_n$,
$n\in \Z$, from \cite{K01}, \cite{K05}.

\begin{lemma}  \lb{Lestim}
The one-spectrum map $v\mapsto \m=(\m_n(v))_{n\in \Z}$ is
a real-analytic map from $\mH$ into $\gJ^o$. Each component $\m_n$,
$n\in\Z$, is compact on $\mH$, and its gradient is given by
\[
\lb{ee} {\pa \m_n(v)\/\pa v(x)}= {\big((\vp , \vp )_1,(\vp , \vp
)_2\big)
 \over \|\vp(\cdot,\m_n(v),v)\|^2} (x,\m_n(v),v).
\]
Moreover, for each fixed $d>1$, the following asymptotic estimates
hold:
$$
\m_n(v)=\pi n-v_{1(cn)}-v_{2(sn)}+\ell^d(n),
$$
\[
\lb{ee1} \tes {\pa \m_n(v)\/\pa v(x)}=-(\cos2\pi nx, \sin2\pi
nx)+\ell^2(n).
\]
uniformly on the indicated bounded subsets of
$[0,1]\times\cB_p(\ve)$  for each fixed $p\in\mH$ and $\ve>0$
\end{lemma}

We define the reflection $\cR$ and the reflection-type operators
$\cF_o,\cF_1, \cF_2$ acting on $\mH$ by
\[
\lb{rA} (\cR v)(x)= v(1-x),\ \ x\in[0,1],\qq {\rm and}\qq
\1_-=-\1_2, \ \ \cF_1=J_1\cR,  \qqq      \cF_2=-\cF_1.
\]

We now state the isomorphism theorem for the basic boundary-value problems from
\cite{KZ26}.

\begin{theorem} \lb{Liso}
\no i) All two-spectrum maps $\t\star \m, \vr\star \n$,  $\vr\star
\m$, and $\t\star \n$ acting from $\mH$ to $\gJ(\Z)$  are
isomorphic, each of them  is a real-analytic bijection between $\mH$
and $\gJ(\Z)$, and they satisfy
$$
\begin{aligned}
\t\star \m=(\vr\star \n)\circ \1_-=(\vr\star \m)\circ
\cF_1=(\t\star \n)\circ \cF_2.
\end{aligned}
$$
\no ii)  Each of the maps $\m\ts (\pm\gr)$, $\n \ts (\pm\gs)$ acting
from $\mH$ to $\gJ^o\ts \ell^2(\Z)$ is a real-analytic bijection between $\mH$ and
$\gJ^o(\Z)\times\ell^2(\Z)$. Moreover, they are isomorphic and
satisfy
$$
\begin{aligned}
\m\ts \gr =(\n \ts \gs )\circ \1_- =(\m \ts (-\gr) )\circ \cF_1=(\n
\ts (-\gs) )\circ \cF_2.
\end{aligned}
$$
\no iii)  Each of the maps $\t\ts (\pm\gt), \vr \ts (\pm\gu ) $
acting from $\mH$ to $\gJ^1(\Z)\ts \ell^2(\Z)$ is a real-analytic
bijection between $\mH$ and $\gJ^1(\Z)\times\ell^2(\Z)$. Moreover,
they are isomorphic and satisfy
$$
\begin{aligned}
\t\ts \gt =(\vr \ts \gu )\circ \1_- =(\vr \ts (-\gu) )\circ
\cF_1=(\t \ts (-\gt) )\circ \cF_2.
\end{aligned}
$$
\end{theorem}

\subsection{Inverse periodic problems}

We consider inverse problems on the circle. First, we define the
gap mapping $v\to \p=(\p_n)_{n\in \Z}$ acting from $\mH$ to $
\ell^2\os \ell^2$ from \cite{K99}. The components $\p_n\in \R^2$
are constructed via the periodic plus Dirichlet eigenvalues plus
signs by
\begin{equation}
\label{gL1q}
\begin{aligned}
&  \textstyle   \p_n=(\p_{1,n},\p_{2,n})\in\R^2, \qqq
|\p_n|^2=\p_{1,n}^2+\p_{2,n}^2= {1\/4}(\l_n^+-\l_n^-)^2,
\\
&     \textstyle \p_{1,n}={1\/2}(\l_n^++\l_n^-)-\mu_n,\qq
\p_{2,n}=\big||\p_n|^2- \p_{1,n}^2  \big|^{1\/2}\sign \gr_n ,\qq
\gr_n =-\log|\vp_2(1,\mu_n)|.
\end{aligned}
\end{equation}
The mapping $\p$ is a real-analytic bijection between $\mH $ and
$\ell^2\os \ell^2$; see Theorem \ref{TKE} below.

 We define another gap mapping   $\gp: \mH \to \ell^2\os
\ell^2$  by $v\to \gp=(\gp_n)_{n\in \Z}$. The components $\gp_n\in
\R^2$ are constructed via the 2-periodic $\l_n^\pm$ plus Neumann
eigenvalues $\n_n$ plus $\sign \gs_n$ by
$$
\begin{aligned}
&\textstyle  \gp_n=(\gp_{1,n},\gp_{2,n})\in\R^2,\qq
|\gp_n|^2=\gp_{1,n}^2+\gp_{2,n}^2= {1\/4}(\l_n^+-\l_n^-)^2,
\\
& \textstyle \gp_{1,n}={1\/2}(\l_n^++\l_n^-)-\nu_n,\qqq
\gp_{2,n}=\Big||\gp_n|^2- (\gp_{1,n})^2  \Big|^{1\/2}\sign \gs_n
,\qq \gs_n =-\ln |\vartheta_1(1,\nu_n)|.
\end{aligned}
$$

Second we consider inverse problems in terms of local maxima and
minima of the Lyapunov function, given by
$\D(\l)={1\/2}(\vp'(1,\l)+\vt(1,\l))$. The Lyapunov function on the
real line  has local maxima and minima at points $\l_n\in
[\l_n^-,\l_n^+]$ for all $n\in \Z$, where $(-1)^n\D(\l_n^\pm)=1$ and
$(-1)^n\D(\l_n)\ge 1$. Define the corresponding map $h: \mH\to
\ell^2\os\ell^2$ as $h: v\to h=(h_n)_{n\in \Z}$  from \cite{K01}.
The components $h_n=(h_{1,n}, h_{2,n})\in \R^2$ are constructed via
maxima and minima of the Lyapunov function plus Dirichlet
eigenvalues plus signs by
\begin{equation}
\label{h75}
\begin{aligned}
 h_{1,n}=\Big||h_n|^2-h_{2,n}^2\Big|^{1\/2}{\rm sign} (\l_n-\mu_n),
 \qqq h_{2,n}=\gr_n=-\log |\vp_2(1,\m_n)|.
 \end{aligned}
\end{equation}
The value $|h_n|^2=h_{1,n}^2+h_{2,n}^2\ge 0$ is uniquely defined by
the equation $\ch |h_n|=|\D(\l_n)|\ge 1$. Recall that
$(-1)^{n}\D(\mu_n)=\ch h_{2,n}$ for all $n\in\Z$ and $|h_n|\ge
|h_{2,n}|$, since $(-1)^n\D$ has the maximum at $\l_n$ on the
segment $[\l_n^-,\l_n^+]$. The mapping $h$ is a real-analytic bijection between $\mH$
and $\ell^2\os \ell^2$.

 We introduce a similar mapping $\gh: \cH\to \ell^2\os\ell^2$ as $\gh: v\to
\gh(v)=(\gh_n(v))_{n\in \Z}$. The components $\gh_n=(\gh_{1,n},
\gh_{2,n})\in \R^2$  are constructed via maxima and minima of the
Lyapunov function plus Neumann eigenvalues plus signs by
$$
\begin{aligned}
\gh_{1,n}=\Big||\gh_n|^2-\gh_{2,n}^2\Big|^{1\/2}{\rm sign}
(\l_n-\nu_n),
 \qqq \gh_{2,n}=- \log |\vartheta_1(1,\nu_n)|.
 \end{aligned}
$$
Recall that $(-1)^{n}\D(\nu_n)=\ch \gh_{2,n}$ for all $n\in\Z$ and
$|\gh_n|\ge |\gh_{2,n}|$, since $(-1)^n\D$ has the local maximum at
$\l_n$ on the segment $[\l_n^-,\l_n^+]$. Recall the results from
\cite{K01}.

\begin{theorem}
\label{TKEh} i) The mapping $h: \mH  \to \ell^2\os \ell^2$ given by
(\ref{h75}) is a real-analytic bijection between $\mH $ and $\ell^2\os \ell^2$.
Furthermore, the following estimates hold:
\begin{equation}
\label{esqh} \tes {1\/2}\|v\| \le \|h\| \le 3\|v\|(1+\|v\|)^{1\/2},
\end{equation}
where $\|v\|^2=\int_0^1|v(x)|^2dx$ and  $\|h\|^2=\sum_{n\in \Z}|
h_{n}|^2$ and the asymptotics as $n\to \iy $,
\[
\label{asph}
\begin{aligned}
h_n(v)=\mF_n v+\ell^d(n),
\\
{\pa h_n(v)\/\pa v(x)}=e^{2\pi nx J}+\ell^d(n),
\end{aligned}
\]
hold  uniformly on bounded subsets of $[0, 1]\ts \cB_\C(u,\ve_u)$
for each fixed $u\in \mH$  and $d>1$. Moreover, the mapping
$h-\mF:\mH\to \ell^2\os \ell^2$ is compact.

\no ii) Let $v,v'\in \mH$ and let $ \cH_2=\int_0^1(|v'|^2+|v|^4)dx$
and $\|h\|_1^2=\|h\|^2+\sum_{n\in \Z}(2\pi n)^2|h_{n}|^2 $. Then
\[
\label{Q2h} \cH_2\le \|h\|_1^2+\|h\|^4, \ \ \ \ \ \|h\|_1^2\leq
(2\pi )^3(1+\|h\| )^2\cH_2.
\]
\end{theorem}

We also use the results of \cite{K05}.

\begin{theorem}
\label{TKE}

\no i) The mapping $\p: \mH  \to \ell^2\os \ell^2$ given by
(\ref{gL1}) is a real-analytic bijection between $\mH $ and $\ell^2\os \ell^2$.
Furthermore, the following estimates
\begin{equation}
\label{esqp} \tes {1\/\sqrt2}\|\p\|\le  \|v\| \le 2\|\p\|(1+\|\p\|),
\end{equation}
where  $\|\p\|^2=\sum_{n\in \Z}
(\p_{1,n}^2+\p_{2,n}^2)={1\/4}\sum_{n\in \Z}|\l_n^+-\l_n^-|^2$, and
asymptotics as $n\to \iy $,
\[
\label{asp}
\begin{aligned}
\p_n(v)=\mF_n v+\ell^d(n),
\\
{\pa \p_n(v)\/\pa v(x)}=e^{2\pi nx J}+\ell^d(n),
\end{aligned}
\]
hold,  uniformly on bounded subsets of $[0, 1]\ts
\cB_\C(u,\ve_u)$ for each fixed $u\in \mH$  and $d>1$. Moreover, the
mapping $\p-\mF:\mH\to \ell^2\os \ell^2$ is compact.

\no ii) Let $v,v'\in \mH$ and $ \cH_2=\int_0^1(|v'|^2+|v|^4)dx$ and
$\|\p\|_1^2=\|\p\|^2+\sum_{n\in \Z}(2\pi n)^2|\p_{n}|^2 $. Then
\[
\label{esqp1} \tes {1\/24}\|\p\|_1^2\le \cH_2\le 8\Big((\pi+\|v\|^2)
\|\p \|_1^2+\|v\|^2\Big).
\]
\end{theorem}

Define the reflection operator $ \cR v= v(1-\cdot)$ for $v\in\mH$.
Introduce an even--odd space $\mH_{eo}=\big\{v\in \mH: v=J_1\cR
v\big\}$ and an odd--even space $\mH_{oe}=\big\{v=(v_1,v_2)^\top:
(v_2,v_1)^\top\in \mH_{eo}\big\}$.

\begin{lemma}
\lb{Te4q}i) The mapping $\gF= e^{{\pi}x J}:\mH_{eo}\to\mH_{oe}$ is  a
bijection between $\mH_{eo}$ and $\mH_{oe}$.

\no ii) Let $v\in\mH_{eo}$. Then the Lyapunov function $\D$ and the
norming mappings satisfy
\[
\lb{Te1-1} \D=\vp_2(1,\cdot)=\vt_1(1,\cdot),
\]
\[
\lb{ee1q} \gr(v)=\gs(v)=\gt(\gF v)=\gu(\gF v)=0\qq \forall \
v\in\mH_{eo}.
 \]
If $\l\in \R$, then
\[
\lb{Te1-2} \D^2(\l)=1  \qqq \Leftrightarrow    \qqq  \vp_1(1,\l)=0
\qq  \ or \qq \vt_2(1,\l)=0.
\]
Moreover, the Dirichlet and Neumann eigenvalues form the endpoints
of the gaps $\g_n=(\l_n^-,\l_n^+)$:
\[
\lb{GNq} \g_n=(\mu_n,\nu_n) \qqq \text{or} \qqq \g_n=(\nu_n,\mu_n),
\qq \forall \  n\in\Z.
\]
\end{lemma}

\no {\bf Proof.} The proof in the Dirac case follows the corresponding argument for
Schr\"odinger operators in \cite{GT84,PT87}; we omit the details.
\BBox

\subsection{The asymptotic relation for smooth $v$}

The matrix $V_x$ has two eigenvalues $\pm |v(x)|$ for each
$x\in [0,1]$. Define the matrix valued functions
$$
\tes X_o:=a^{-1}y_0a_0,\qqq W=JV^2-V', \qqq a_x=\1_2-\ve V_x,\qqq
\ve=\frac{1}{2\l}.
$$
Set $\mB_v=\{\l:|\l|\ge \|v\|_{\iy}\}$. If  $\l\in \mB_v, |\l|\to
\iy$, and $x\in [0,1]$, then we have:
\[
\lb{ea1}
\begin{aligned}
&  a_x^{-1}=\1_2+\ve V_x+\ve^2 V_x^2+...,
 \\
&   |a_x^{-1}-\1_2-\ve V_x|\le 2|\ve|^2|v(x)|^2.
\end{aligned}
\]

\begin{lemma}  \lb{Tasp}
Let $v,v'\in \mH$ and $\l\in\mB_v$.  Then the  solution $y(x,\l )$
of the equation $Jy'+Vy=\l y , \ y(0,\l )=\1_2$, has the form
\[
\lb{ass1}
\begin{aligned}
y(x,\l)=X_o(x)+\ve a_x^{-1}\int_0^xe^{\l J(t-x)}W_ty(t,\l)dt,
\end{aligned}
\]
and
\[
\lb{ass2}
\begin{aligned}
& y(x,\l)=X_o(x,\l)+\ve X_1(x,\l)+\ve^2 X_2(x,\l),
\\
& X_{1}=a_x^{-1} \int_0^x e^{\l J(t-x)}W_tX_{o}(t,\l)dt,\ \
X_{2}=\int_0^xe^{\l J(t-x)}W_tdt
\int_0^te^{\l J(s-t)}W_sy(s,\l)ds,
\end{aligned}
\]
\[
\lb{eX2}
|X_{2}(x,\l)|\le e^{\|v\|}{ \z^x\/2}\rt(\int_0^x|W_s| ds\rt)^2,
\qq \z=e^{|\Im \l|}.
\]

\end{lemma}

\no {\bf Proof.}  The matrix-valued solution of the  equation $
Jy'+Vy=\l y , \  y(0,\l )=\1_2,\  x\in [0,1] $,
 has the representation
\[
\lb{16} y (x,\l)=y_0(x,\l)+\int_0^xe^{-\l J(x-t)}JV_t y(t,\l)dt, \qq
y_0=e^{-\l xJ},
\]
for each $(\l,v)\in \C\ts \mH_\C$. The function $F(x):=e^{\l
xJ}Jy(x)$ has the derivative
\[
F'= (Je^{\l xJ}y)'=-e^{\l xJ}Vy.
\]
Then  integration by parts yields
$$
\begin{aligned}
e^{\l xJ}(y (x)-y_0(x))=-\int_0^xe^{\l Jt}V_tJy(t)dt=\ve \int_0^x
\Big(e^{2\l Jt}J\Big)' V(t)  F(t)dt
\\
=\ve \Big(e^{2\l Jt}J\Big)V_tF(t)\rt|_0^x-\ve\int_0^xe^{2\l
Jt}J\rt(V'_tF(t)+V_tF'(t)\Big)dt
\\
=\ve \Big(e^{2\l Jx}JV_xF(x)- JV_0J \rt)-\ve\int_0^xe^{2\l
Jt}J\rt(V'_te^{\l tJ}J-V_te^{\l tJ}V_t\Big)y(t)dt
\\
=\ve \Big(e^{\l Jx}V_xy(x)- V_0\rt)-\ve\int_0^xe^{\l
Jt}J\rt(V'_tJ-V_t^2\Big)y(t)dt,
\end{aligned}
$$
which yields \er{ass1}, since $J(V'J-V^2)=V'-JV^2=-W$.  Successive
approximation yields \er{ass2}. From \er{ey21} with $C=e^{\|v\|}$,
we obtain
$$
\begin{aligned}
 |X_{2}(x)|\le |\int_0^xe^{\l J(t-x)}W_tdt
\int_0^te^{\l J(s-t)}W_sy(s)ds|
\le \int_0^x \z^{x-t}|W_t|dt
\int_0^t\z^{(t-s)}|W_s|  C\z ^{ s}ds
\\
=C\z^x\int_0^x |W_t|dt
\int_0^t|W_s| ds={C \z^x\/2}\rt(\int_0^x|W_s| ds\rt)^2.
\end{aligned}
$$
\BBox

Let $\z=e^{|\Im \l|}$.  From  \er{ea1} we have
\[
\lb{ea2}
\begin{aligned}
& X_o=a^{-1}y_0a_0=y_0+\ve X_{o1}+\ve^2 X_{o2}+\ve^3 O(\z^ x),
 \\
&  X_{o1}=Vy_0-y_0V_0,\qqq
\end{aligned}
\]
as $|\l|\to \iy$.
We determine the asymptotics  of $y(1,\l)$ at large $\l$.

\begin{lemma}  \lb{Tasp2}
Let $v,v'\in \mH$  and $\l\in\mB_v, \ \ve=1/(2\l)$.  Then the
solution of the equation $Jy'+Vy=\l y , \ y(0,\l )=\1_2$, has the
asymptotics  as $|\l|\to \iy$:
\[
\lb{ass3}
\begin{aligned}
y(1,\l)=y_0(1)+\ve (X_{o1}(1,\l)+ K_1(1,\l ))+\ve^2 O(\z),
\\
 K_1=e^{-\l J}\rt[J\|v\|^2 -\mF_\l V'
 \rt]=Je^{-\l J}\|v\|^2+o(\z),
\end{aligned}
\]
where $\mF_\l V=\int_0^1 e^{\l J2x}V_xdx$ and $\z=e^{|\Im \l|}$. If,
in addition, $v''\in \mH$, then we have
\[
\lb{2dv} e^{-\l J}(\mF V')(\l)= J\ve \Big(e^{-\l J}V_0'-e^{\l J}V_1'
\Big) +\ve o(\z).
\]

\end{lemma}

\no {\bf Proof.} From \er{ass2} and \er{ea2}  we obtain
\[
\lb{asd2}
\begin{aligned}
 X_{1}(1)  =a_1^{-1} \int_0^1 e^{\l J(t-1)}W_t\big( y_0(t)+\ve
 X_{o1}(t)+\ve^2o(\z^t)\big)dt=X_{10}+\ve X_{11},
 \\
X_{10}
  =a_1^{-1} \int_0^1 e^{\l J(t-1)}W_t y_0(t)dt,
  \ \
X_{11}
  =a_1^{-1} \int_0^1 e^{\l J(t-1)}W_t (X_{o1}(t)+\ve o(\z^t))dt,
\end{aligned}
\]
where we have
$$
\begin{aligned}
&  X_{10}(1)
  = a_1^{-1} \int_0^1 e^{\l J(t-1)}(JV_t^2-V_t') e^{-\l t J }dt
 = a_1^{-1}  e^{-\l J}\rt[ \int_0^1
JV_t^2dt -\int_0^1 e^{\l J2t}V_t'dt \rt]
\\
= &  a_1^{-1}  e^{-\l J}\rt[J\|v\|^2 -\int_0^1 e^{\l J2t}V_t'dt \rt]
 = a_1^{-1}  e^{-\l J}\rt[J\|v\|^2 -\mF(V')(\l)\rt]=K_1+\ve O(\z).
\end{aligned}
$$
The asymptotic relation $\int_0^1 e^{\l J2x}V_xdx=o(\z)$ follows
from the main properties of the Fourier transform. By definition
$X_{o1}=Vy_0-y_0V_0$, we obtain
$$
\lb{asd3}
\begin{aligned}
&  X_{11}  = a_1^{-1} \int_0^1 e^{\l J(t-1)}W_t (X_{o1}(t)+\ve
o(\z^t))dt=  a_1^{-1} \int_0^1 \z
^{(1-t)}W_tO(\z^t)dt=O(\z)(\|v'\|+\|v\|^2).
\end{aligned}
$$
Finally, let $v''\in \mH$. Then
$$
\begin{aligned}
(\mF V')(\l)=-J\ve \int_0^1 (e^{\l J2x})'V_x'dx = J\ve
\Big(V_0'-e^{\l J2}V_1'  \Big) +J\ve \int_0^1 e^{\l J2x}V_x''dx,
\end{aligned}
$$
which yields \er{ass3}. \BBox

We recall the asymptotics from \cite{L87}.

\begin{proposition} \lb{T-asym-Eigen}
Let $v, v'\in\mH$     and     $n\to \pm\iy$. Then the following
asymptotics hold:
\[
\lb{asym-m}
\m_n(v)=\m_n^o+\tes{1\/2\m_n^o}\big(\|v\|^2+v_2^-\big)+\ell^2_1(n),
\]
\[
\lb{asym-n}
\n_n(v)=\n_n^o+\tes{1\/2\n_n^o}\big(\|v\|^2-v_2^-\big)+\ell^2_1(n),
\]
\[
\lb{asym-t}
\t_n(v)=\t_n^o+\tes{1\/2\t_n^o}\big(\|v\|^2-v_2^+\big)+\ell^2_1(n),
\]
\[
\lb{asym-vr}
\vr_n(v)=\vr_n^o+\tes{1\/2\vr_n^o}\big(\|v\|^2+v_2^+\big) +\ell^2_1(n),
\]
where $v_{j}^\pm=v_j(1)\pm v_j(0)$, $j=1,2$, and
\[
\lb{asym-rs}
\begin{aligned}
\gr_n(v)=\tes-{v_1^-\/2\m_n^o}+\ell^2_1(n),\qqq
 \gs_n(v)=\tes{v_1^-\/2\m_n^o}+\ell^2_1(n),
 \\
   \gt_n(v)=\tes-{v_1^+\/2\t_n^o}+\ell^2_1(n),\qqq
\gu_n(v)=\tes{v_1^+\/2\t_n^o}+\ell^2_1(n).
\end{aligned}
\]
\end{proposition}

\section{Symmetric Zakharov--Shabat operators and weighted operators \lb{Sec4}}
\setcounter{equation}{0}

\subsection{SZS operators on the unit interval}
We consider  SZS operators $S_{ij}=J{d\/dx}+uJ_2$ with  the
corresponding boundary conditions and discuss their properties.

\begin{lemma}  \lb{Tsps}
Let $V=uJ_2, u\in \cL$. Then

\no i)   The solution of the equation $Jf'=-Vf$ has the form $f=\ma
c_1w\\ c_2/w\am$ for some constants $c_1, c_2$, and, in particular,
$$
\vt(\cdot,0)=\ma w\\ 0\am, \qqq \vp(\cdot,0)=\ma 0\\ 1/w\am.
$$
\no ii) The spectrum of each   $S_{ij}, i,j\in \{1,2\}$ is symmetric
with respect to  zero, and we have
\[
\tes \lb{sy1q} J_1S_{ij}J_1=-S_{ij},\qq i,j\in \{1,2\},\qqq
\]
\[
\lb{sy2}
\begin{aligned}\m_0=0,\qq \n_0=0,\qq
(\m_n,\n_n,\t_n,\vr_n)=-(\m_{-n},\n_{-n},\t_{-n},\vr_{-n}),\qq n\in
\N.
\end{aligned}
\]
There are no other eigenvalues and the operators $S_{12}, S_{21}$ do
not have eigenvalues equal to zero. The functions $\vp_1(x,\l),
\vt_2(x,\l)$ are odd and $\vp_2(x,\l), \vt_1(x,\l)$  are  even in
$\l\in\C$ for each $x\in [0,1]$.

\no  iii) The norming constants of each $S_{ij}, i,j\in \{1,2\}$
have the properties
\[
\lb{ncsw}
\begin{aligned}
\tes \gr_{0} =u_0=\int_0^1udx=-\gs_{0},\qqq  (\gr_n,\gs_n, \gt_n,
\gu_n)=(\gr_{-n}, \gs_{-n}, \gt_{-n}, \gu_{-n}),\qqq n\in  \N,
\end{aligned}
\]
\[
\lb{n22}
\begin{aligned}
&  \|\vp(\cdot,0)\|^2=\int_0^1{dx\/w^2}=-\dot\vp_1(1,0)\vp_2(1,0)
=-{\dot\vp_1(1,0)\/w(1)},
  \\
&
\|\vt(\cdot,0)\|^2=\int_0^1w^2{dx}=\dot\vt_2(1,0)\vt_1(1,0)=\dot\vt_2(1,0)w(1).
\end{aligned}
\]
\end{lemma}

\no {\bf Proof.} i) The equation $Jf'=-Vf$ is equivalent to the system $f_2'=-uf_2,
f_1'=uf_2$.
Then its solution has the form $f=\ma c_1w\\
c_2/w\am$ for some constants $c_1, c_2$, which gives
$\vt(\cdot,0)=\ma w\\0\am, \vp(\cdot,0)=\ma 0\\ 1/w\am$.

\no ii)  From  \er{j1}, we have for the case $V=uJ_2$ and
$\pa={d\/dx}$:
\[
\lb{b1}
\begin{aligned}
J_1(J\pa+V)J_1=-\pa J_1J_2+vJ_1J_2J_1=-\pa J-vJ_2=-(J\pa+V).
\end{aligned}
\]
Then the spectrum $\sp(S_{ij}), i,j\in \{1,2\}$ is symmetric with
respect to zero, since the operator $J_1=\diag(1,-1)$ maps the
domain of $S_{ij}$ onto itself. Similar arguments imply that the
functions $\vp_1(x,\l), \vt_2(x,\l)$ are odd and $\vp_2(x,\l),
\vt_1(x,\l)$ are  even in $\l\in\C$ for each $x\in [0,1]$. This and
i) give \er{sy2}.

\no iii) Consider the norming constants $\gr_n$; the proofs for the
remaining norming constants are similar. The function $\vp_2(1,\l)$
is even in $\l\in\C$; therefore, by \er{sy2},
$$
\begin{aligned}
 e^{-\gr_{-n}} =|\vp_2(1,\m_{-n})|=|\vp_2(1,-\m_{n})|=|\vp_2(1,\m_{n})|=e^{-\gr_{n}}.
\end{aligned}
$$
The proofs for the other cases in \er{ncsw} are similar. We show
\er{n22}   for $\m_0=0$. From  i)  we obtain
$\vp_2(\cdot,0)=1/w(x)$, and this implies $ \gr_{0} =-\log
|1/w(1)|=u_0=\int_0^1udx $. From \er{ss1q} and i), we get \er{n22}
for $\m_o=0$. The proof for $\n_o=0$ is similar. \BBox

\begin{lemma}  \lb{Taenc}

\no i) Each of the one-spectrum maps $\m, \n$ acting from $\cL$
into $\cJ^o$ is real analytic.

\no ii) Each of the one-spectrum maps $\t, \vr$ acting from $\cL$
into $\cJ^1$ is real analytic.

\no iii) Each of the norming constant mappings $\gr, \gs, \gt, \gu$
acting from $\cL$ to $\ell^2(\Z)$ is real analytic.

\end{lemma}

\no {\bf Proof.} The results of i)--  iii) follow from Theorem
\ref{Liso}. \BBox

\begin{theorem} \label{Tfa3}
Let $H$ and $K$ be a real separable Hilbert spaces equipped with
norms $\|\cdot \|$ and $\|\cdot \|_1$, respectively. Let  $H=H_1\os
H_2$ for some subspaces $H_1, H_2$, and let $f=(f_1,f_2)$, where
$f_j:H\to K_j, j=1,2$ with $K=K_1\os K_2$. Suppose that a map $f: H
\to K$ is real analytic and $f_2(u)=0$ for all $u\in H_1$, where
$H_1$ is a subspace of $H$. Let $v_o=(u_o,0)$. If $\|f'(u)h\|>0$ for
all $ \|v-v_o\|\le \ve$ and $(u,h)\in H_1\ts H$ with $h\ne 0$, then
$\|f_1'(u)h_1\|>0$  for all $u,h_1\in H_1$ with $h_1\ne 0$.

\end{theorem}

\subsection{Periodic SZS operators}

We consider the 2-periodic SZS operators  given by
$$
S_{per}f=Jf'+Vf, \qqq V= u\ma 0& 1\\ 1& 0\am=uJ_2, \qq u\in \cL,
$$
 where the function $u\in \cL$ is 1-periodic and   $f=(f_1,f_2)^\top$.
The spectrum of $ S_{per} $ consists of the eigenvalues $\l^\pm_{n},
n\in \Z$ which satisfy
$$
\begin{aligned}
& .....<\l^-_{1}\le \l^+_{1}<.... \le \l^+_{n-1}<
\l^-_n\le\l^+_{n}<...,
\\
& \l^\pm_{n}=\pi n+o(1)\qqq  \as \qq n\to \pm\infty.
\end{aligned}
$$
The eigenvalues $\tau_n, \varrho_n, $ and $\mu_n, \nu_n$  have the
known  relations  (see Fig. \ref{fig1})
$$
\begin{aligned}
 \tau_n, \varrho_n\in (\l^+_{n-1},\l_{n}^-),\qqq  {\rm
and }\ \  \mu_n, \nu_n\in [\l^-_n,\l^+_{n}],\qqq \forall \ n\in \Z.
\end{aligned}
$$
Here the equality $\l_n^-=\l_n^+$ means that $\l_n^-$ is a double
eigenvalue.  The eigenfunctions corresponding to $\l_{n}^{\pm}$ have
period 1 when $n$ is even, and they are antiperiodic,
$y(x+1)=-y(x),\ x\in\R $, when $n$ is odd.

\begin{lemma}  \lb{Tsper}
i)   The spectrum of  $S_{per}$ is symmetric with respect to zero
and we have
\[
\begin{aligned}
\tes \lb{sy1}
&  J_1S_{per}J_1=-S_{per}, \\
& \l^\mp_n =-\l^\pm_{-n},\qqq\qqq \forall \ n\in
\N.
\end{aligned}
\]
ii) There is an estimate for the gap $\g_0=(\l_0^-,\l_0^+)$ and
$u_o:=\int_0^1 udx=0$ given by
\[
\lb{sy2q}
\begin{aligned}
 \D(0)=\ch u_o=\ch |h_o|,
\\
|u_o|=|h_o|\ge |\g_0|/2.
\end{aligned}
\]
Moreover, the gap $\g_0$ is empty if and only if $u_o=0$.

\end{lemma}

\no {\bf Proof.} i)  From  \er{j1} we have
$$
\begin{aligned}
J_1(J\pa+V)J_1=-\pa J_1J_2+vJ_1J_2J_1=-\pa J-vJ_2=-(J\pa+V).
\end{aligned}
$$
Then the spectrum of each $\sp(S_{ij}), i,j\in \{1,2\}$ is symmetric
with respect to zero, since the operator $J_1=\diag(1,-1)$. This and
i) give \er{sy2}.

\no ii) Lemma  \ref{Tsps} gives that $\vt(\cdot,0)=(w,0)^\top$,
 $\vp(\cdot,0)=(0,1/w)^\top$. Then $\D(0)=\ch u_o=\ch |h_o|$,
which yields $|h_o|=|u_o|$. Using the estimate $|h_o|\ge |\g_0|/2$, we obtain
\er{sy2q}.

If   $u_o=0$, then \er{sy2} implies   $|\g_0|=0$. Conversely, if
$|\g_0|=0$, then it is known that $|h_o|=0$;  see \cite{K96}. This
yields $|h_o|=|u_o|=0$. \BBox

\subsection{SZS operators and weighted operators}

We establish relations between the eigenvalues and norming constants
of the operators $S_{ij}$ and $\I_{ij}, i,j\in \{1,2\}$.

\begin{lemma}  \lb{Tfs}
i) For $v=(0,u)$, $u\in \cL$,  the following identities hold:
\[
\lb{fs1} \vp=w\ma -\l \F\\ \F'\am,\qqq \vt=w\ma  \vT\\
-\vT'/\l\am,
\]
$$
\lb{fs2} \ca \vp_1(x,\l,v)=-\l w(x) \F(x,\l,u) \\
\vp_2(x,\l,v)=w(x)\F'(x,\l,u) \ac ,
\qqq  \ca\vt_1(x,\l,v)= w(x)\vT(x,\l,u)\\
\vt_2(x,\l,v)=- w(x)\vT'(x,\l,u)/\l\ac.
$$
ii) The eigenvalues and the norming constants of the operators
$S_{ij}$ and $\I_{ij}, i,j\in \{1,2\}$, satisfy
\[
\lb{fs3}
\begin{aligned}
(\m_n,\n_n,\t_n,\vr_n)=(\hat\m_n,\hat\n_n,\hat\t_n,\hat\vr_n),\qq
n\in \N,
\end{aligned}
\]
  \[
\lb{fs4}
\begin{aligned}
  (\gr_n,\gs_n,\gt_n,\gu_n)=(\hat\gr_n, \hat\gs_n,\hat\gt_n,\hat\gu_n),
  \qq
n\in \N.
\end{aligned}
\]
\end{lemma}

\no {\bf Proof.} i) For $\l\ne0$, we rewrite the equation
$-w^{-2}(w^2g')'=\l^2 g$ as the ZS system. We define
\[
\lb{gf}
\begin{aligned}
\gf_1=y=w g,\qqq  \gf_2={w g'\/-\l}.
\end{aligned}
\]
Then from $-w^{-2}(w^2g')'=\l^2 g$, we have the system
$$
\l f_1=w^{-1}\rt({w^2g'\/-\l}\rt)'=w^{-1}(w \gf_2)'=\gf_2'+u\gf_2
,\qqq \l\gf_2=-w (w^{-1}\gf_1)'=-\gf_1'+u\gf_1,
$$
which yields the ZS system:
\[
\lb{24}
\begin{aligned}
\ca   \gf_2'+u\gf_2=\l \gf_1
\\
-\gf_1'+u\gf_1=\l \gf_2 \ac,
\qq J\gf'+V\gf=\l\gf,\qq \gf=\ma \gf_1\\
\gf_2\am,\qqq V=u J_2.
\end{aligned}
\]
By the definition \er{gf}, we obtain \er{fs1} and \er{fs2}.

ii) The eigenvalues $\t_n$ and $\hat\t_n, n\in\N$, are zeros  of the
functions $\vp_2(1,\l,u)$ and $\F'(1,\l,u)$ respectively. From i) we
obtain $\vp_2(1,\l,u)=w(1)\F'(1,\l,u)$, which yields $\t_n=\hat\t_n$
for all $n\in\N$. The proof of the other cases is similar.

iii) By definitions of the norming constants and \er{fs1}, we obtain
\er{fs4}.
 \BBox

\subsection{Trace formulas}

We derive the large-energy asymptotics of the fundamental solution $y$.

\begin{lemma}  \lb{Tasp3}
Let $u,u'\in \cL$, $\l\in\mB_v$, and $V=uJ_2$.  Then the solution
$y(x,\l )$ of the equation $Jy'+Vy=\l y , \ y(0,\l )=\1_2$ has the
asymptotics
\[
\lb{ass4}
\begin{aligned}
y(1)=\ma \vt_1 & \vp_1\\ \vt_2 & \vp_2
   \am=\ma c & -s \\ s    & c\am+\ve \ma
s(u_++\|u\|^2) & c(u_- +\|u\|^2)\\ c(u_- -\|u\|^2)&
-s(u_+-\|u\|^2)\am+\ve o(\z),
\end{aligned}
\]
where $u_\pm =u_1\pm u_0$, $c=\cos \l, s=\sin \l$, and $\z=e^{|\Im
\l|}$.
\end{lemma}

\no {\bf Proof.} Let  $c=\cos \l, s=\sin \l$. From \er{ea2} we
have
$$
\begin{aligned}
& X_{o1}=u_1J_2e^{-\l J}-u_0e^{-\l J}J_2=u_1J_2(c-Js)-u_0(c-Js)J_2
\\
& =cJ_2(u_1-u_0)-s(u_1J_2J-u_0JJ_2)=cu_-J_2+s(u_1+u_0)J_1
=cu_-J_2+su_+J_1
\end{aligned}
$$
 and
$$
\begin{aligned}
K_1=Je^{-\l J}\|v\|^2-e^{-\l J}\mF(V')(\l) = e^{-\l J}J\|u\|^2+o(\z)
=(cJ+s)\|u\|^2+o(\z).
\end{aligned}
$$
This yields
$$
\begin{aligned}
X_{o1}+K_1=\ma su_+ & cu_- \\ cu_-    & -su_+\am + \|u\|^2 \ma s & c  \\
-c& s \am
 =\ma s(u_++\|u\|^2) & c(u_- +\|u\|^2)\\ c(u_- -\|u\|^2)
& -s(u_+-\|u\|^2)\am
\end{aligned}
$$
and then we obtain \er{ass4}.
 \BBox

The following corollary follows from Proposition \ref{T-asym-Eigen}.

\begin{corollary} \lb{Tseig}
Let $u, u'\in\cL$. The following asymptotics hold as $n\to\pm \iy$:
\[
\lb{Am} \m_n(u)=\m_n^o+\tes{1\/2\m_n^o}\big(\|u\|^2+u^-+
\ell^2(n)\big),
\]
\[
\lb{An}
\n_n(u)=\n_n^o+\tes{1\/2\n_n^o}\big(\|u\|^2-u^-+\ell^2(n)\big),
\]
\[
\lb{At}
\t_n(u)=\t_n^o+\tes{1\/2\t_n^o}\big(\|u\|^2-u^++\ell^2(n)\big),
\]
\[
\lb{Avr}
\vr_n(u)=\vr_n^o+\tes{1\/2\vr_n^o}\big(\|u\|^2+u^++\ell^2(n)\big),
\]
 where $u^\pm=u(1)\pm u(0)$.
Moreover, $(\gr_n(u))_1^\iy, \ (\gs_n(u))_1^\iy,\  (\gt_n(u))_1^\iy,\
(\gu_n(u))_1^\iy\in \ell_1^2$.

\end{corollary}

We determine the trace formulas

 \begin{lemma}  \lb{Tasp4}
Let $u,u'\in \cL$ and $V=uJ_2$.  Then the following identities hold:
\[
\lb{ass5}
\begin{aligned}
u(1)=2\sum_{n\ge 1}\Big({e^{-\gt_n}\/|\dot\vp_2(1,\t_n)|}-1\Big),
\end{aligned}
\]
\[
\lb{asst}
\begin{aligned}
\Big(1-{e^{-2u_o}\/\|1/w\|^2}\Big)-u(1)=2\sum_{n\ge
1}\Big({e^{-\gr_n}\/|\dot\vp_1(1,\m_n)|}-1\Big).
\end{aligned}
\]
\end{lemma}

\no {\bf Proof.} i) To show  \er{ass5}   we define the functions
$$
f(z)={\vp_1(1,\l)\/\l \vp_2(1,\l)},\qqq f_o(z)=-{\sin \l\/\l \cos
\l} ,\qqq          z=\l^2.
$$
These functions $f, f_o$ are meromorphic with simple real poles
$z_n=\t_n^2, n\in\N $, and  $z_n^o=(\t_n^o)^2, n\in\N$,
respectively. Therefore,   $(-1)^{n}\dot\vp_2(1,\t_n)>0$ and
$e^{-\gt_n}=(-1)^n\vp_1(1,\t_n)$ give
$$
  \res_{z_n} f(z)=\res_{z_n}{\vp_1(1,\l)\/\l
\vp_2(1,\l)}={\vp_1(1,\t_n)2\t_n\/\t_n
\dot\vp_2(1,\t_n)}={2e^{-\gt_n}\/|\dot\vp_2(1,\t_n)|}.
$$
Let $s=z-z_n^o\to 0$ for some $n\in\N$. Then we have
$$
f_o(z)=-{\sin \l\/\l \cos\l}={2\/s}\Big(1-{s\/4z_n^o}+O(s^2)\Big),
$$
which yields
$$
  \res_{z_n^o} f_o(z)=2,\qq \res_{z_n^o} f_o^2(z)=-{2\/z_n^o}.
$$
Consider $z$ on the contour $G_m=\{|z|=(\pi m)^2\}$, where $m\in\N$ and $ m\to\iy$. Let
$$
A=u_-+\|u\|^2,\qq B=u_+-\|u\|^2,\qq c=\cos \l, \qq s=\sin \l,\qq
\z=e^{|\Im \l|},\qq \d={1\/2z}.
$$
The asymptotic estimates \er{ass4} imply
$$
\begin{aligned}
f(z)={ -s+ cA/(2\l)+o(\z/\l)\/ \l (c- sB/(2\l)  + o(\z/\l))}
={f_o(z)+\d A+o(\z\d)\/1+(B/2)f_o(z) +o(\z\d)}
\\
=\Big(f_o(z)+\d A+o(\d)\Big)\Big(1-(B/2)f_o(z)+(B/2)^2f_o^2(z) +o(\d)\Big)
\\
=f_o(z)+A\d -(B/2)f_o^2(z)    +o(\d).
\end{aligned}
$$
 Applying the Cauchy Theorem to
 $F_m={1\/2\pi i}\int_{G_m}\big(f(z)-f_o(z)\big)dz$  as $m\to \iy$, one obtains
$$
\begin{aligned}
F_m={A\/2}- {B\/2}\cdot\sum_{1}^m \res_{z_n^o}f_o^2(z)+o(1)={A+B\/2}
+o(1)=u(1)+o(1),
\end{aligned}
$$
where we have used
$$
-\sum_{n=1}^m \res_{z_n^o}f_o^2(z)\to
{2\/\pi^2}\sum_{n=1}^{+\iy}{1\/(n-{1\/2})^2}= {2\/\pi^2}\cdot
{\pi^2\/2}=1.
$$
Then we get
$$
\begin{aligned}
 F_m=\sum_{n=1}^m
\left(\res_{z_n}f(z)-\res_{z_n^o}f_0(z)\right)=
2\sum_{1}^m\rt({e^{-\gt_n}\/|\dot\vp_2(1,\t_n)|}-1\rt)=u(1)+o(1).
\end{aligned}
$$
Combining these computations yields \er{ass5}.

ii) To show  \er{asst}  we the define function $
f(z)={\vp_2(1,\l)\/\l \vp_1(1,\l)}, z=\l^2 $. The function $f$ is
meromorphic with simple real poles $z_o=0,z_n=\m_n^2, n\in\N $.
Using $(-1)^{n}\dot\vp_1(1,\m_n)>0$ and
$e^{-\gr_n}=(-1)^n\vp_2(1,\m_n)$, we obtain
$$
\begin{aligned}
&   \res_{z_n} f(z)=\res_{z_n}{\vp_2(1,\l)\/\l
\vp_1(1,\l)}={\vp_2(1,\m_n)2\m_n\/\m_n
\dot\vp_1(1,\m_n)}=-{2e^{-\gr_n}\/|\dot\vp_1(1,\m_n)|},\qqq n\in\N,
\\
& \res_{z_o=0} f(z)=\res_{z_o=0}{\vp_2(1,\l)\/\l
\vp_1(1,\l)}={\vp_2(1,0)\/
\dot\vp_1(1,0)}={e^{-\gr_o}\/\dot\vp_1(1,0)},\qqq \qq
\qq n=0.
\end{aligned}
$$
If $u=0$, then we have the function  $f_o(z)=-{\cos \l\/\l \sin
\l}$, which is meromorphic with simple real poles $z_n^o=(\pi n)^2,
n=0,1,2,\ldots$. Let $s=z-(\m_n^o)^2\to 0$ for some $n\in\N$. Then
$h=\l-\m_n^o={s\/(2\m_n^o+h)}$, and we obtain
$$
f_o(z)=-{\cos \l\/\l \sin \l}=-{\cos h\/(\m_n^o+h) \sin
h}=-{1+O(s^2)\/h(\m_n^o+h)}=-{2\/s}\Big(1-{s\/4z_n^o}+O(s^2)\Big),
$$
since we have
$$
{1\/h(\m_n^o+h)}={(2\m_n^o+h)\/s(\m_n^o+h)}=
{2(1+{h\/2\m_n^o})\/s(1+{h\/\m_n^o})}=
{2(1-{h\/2\m_n^o})\/s(1+O(s^2))}={2\/s}\Big(1-{s\/4z_n^o}+O(s^2)\Big).
$$
Thus we obtain
$$
\res_{z=0} f_o=-1, \qqq
  \res_{z_n^o} f_o(z)=-2,\qq \res_{z_n^o} f_o^2(z)=-{2\/z_n^o}, \qq n\in \N.
$$
Compute the residue of $f_o^2$ at $z=0$. We examine the behavior of
$f_o^2(z)={\cos^2 \l\/z\sin^2 \l}$ as $z\to 0$:
$$
\begin{aligned}
f_o^2(z)={1\/z\sin^2 \l}-{1\/z}={1\/z^2(1- {1\/3}z+O(z^2))}-{1\/z}
\qq   \Rightarrow\qq \res_{z=0} f_o^2=-{2\/3}.
\end{aligned}
$$
Consider $z$ on the contour $C_m=\{|z|=\pi^2 (m+{1\/2})^2\},
m\to\iy$. The estimates \er{ass4} imply
$$
\begin{aligned}
f(z)={  c- sB/(2\l)  +o(\z/\l)\/ \l (-s+cA/(2\l)+ o(\z/\l))
}={f_o(z)+\d B+o(\d \z)\/1+ f_o(z){A\/2}+ o(\d\z)}
\\
\tes =\big[f_o(z)+B\d+o(\d)\big]\big[1-f_o(z){A\/2}+ o(\d)\big] =
f_o(z)+B\d-f_o^2(z){A\/2}   +o(\d).
\end{aligned}
$$
 Applying the Cauchy Theorem to $F_m={1\/2\pi i}\int_{C_m}\big(f(z)-f_o(z)\big)dz$
    as $m\to \iy$, one obtains
\[
\lb{tt1}
\begin{aligned}
 F_m=\Big(1+{e^{-\gr_o}\/\dot\vp_1(1,0)}\Big)-
 2\sum_{1}^m\Big({e^{-\gr_n}\/|\dot\vp_1(1,\m_n)|}-1\Big)
\\
\tes ={B\/2}- {A\/2}\cdot\sum_{0}^m
\res_{z_n^o}f_o^2(z)+o(1)={A+B\/2} +o(1)=u(1)+o(1),
\end{aligned}
\]
since
$$
-\sum_{n=0}^m \res_{z_n^o}f_o^2(z)\to
{2\/3}+\sum_{n=1}^{+\iy}{2\/(\pi n)^2}={2\/3}+ {2\/\pi^2}\cdot
{\pi^2\/6}=1.
$$
 Substituting  $-e^{u_o}\int_0^1{dx\/w^2}=\dot\vp_1(1,0)$
from \er{n22} into \er{tt1}, we obtain \er{asst}. \BBox

\section{Isomorphic inverse problems on a finite interval \lb{Sec5}}
\setcounter{equation}{0}

\subsection{Preliminary results}
We begin by proving the main results.

\no {\bf Proof of Theorem \ref{T1}.} We use arguments from \cite{K19}.
Each $u\in\cL$ has the odd extension
$\wt u\in\wt\cL_{od}$ given by \er{od1}. On
$\wt\cL_{od}$, we define the gap-length mapping
$\wt\p_{(s)}:\wt\cL_{od}\to\ell^2(\N)$ by
\[
\lb{pe1} \tes \wt u\to \wt\p_{(1)}=(\wt\p_{1,n})_{n\in \N}, \qq
\wt\p_{1,n} ={1\/2}(\wt\l_n^-+\wt\l_n^+)-\wt\m_n,
\]
where $\wt\l_n^\pm$ and $\wt\m_n$ are the 4-periodic and Dirichlet
eigenvalues, respectively, for $\wt u\in\wt\cL_{od}$. By
Theorem~\ref{Tps}, the mapping $\wt u\to\wt\p_{(s)}$ is a RAB from
$\wt\cL_{od}$ onto $\ell^2(\N)$. Equations~\er{Ev1} and \er{Ev4}
give $\wt\p_{1,n}={1\/2}(\wt\n_n-\wt\m_n)$ and the components of the
four-spectra mapping $\gf=(\gf_n)_{n\in\N}$ satisfy
$$
\begin{aligned}
& \gf_{2n-1}(u)=\vr_n(v) -\t_n(u)=\n_{2n-1}(\wt u) -\m_{2n-1}(\wt
u)=\wt\p_{1,2n-1}(\wt u),
\\
& \gf_{2n}(u)=\n_n(u) -\m_n(u)=\n_{2n}(\wt u) -\m_{2n}(\wt u)
=\wt\p_{1,2n}(\wt u),
\end{aligned}
$$
for every $n\in\N$; hence $\gf(u)=\wt\p_{(s)}(\wt u)$. Then it
follows from Theorem~\ref{Tps} that $\gf:\cL\to\ell^2$ is a RAB from
$\cL$ onto $\ell^2(\N)$. The definition \er{pe1}, the identity
$\int_0^2\wt u^2dx=2\int_0^1u^2dx$, and \er{epu} yield \er{egf}.
\BBox

\no {\bf Proof of Theorem \ref{T2}.}
 i) By Theorem~\ref{T1}, the
mapping $\cU_\s=\gf^{-1}\ci(\s\gf):\cL\to\cL$ is a RAB of $\cL$ onto
itself. Estimate~\er{egf} shows that $\cU_\s$ is bounded on every
ball $\{\|v\|\le r\}$. The definition of $\cU_\s$ immediately gives
 $\cU_\s=\cU_\s^{-1}$ and $\cU_\s\ci\cU_{\s'}=\cU_{\s\s'}=\cU_{\s'}\ci\cU_\s$
 for all $\s,\s'\in\gS$.

We show \er{dUq}. By (\ref{Ev4}), the 4-periodic eigenvalues
$\{\widetilde\l_n^\pm:n\in\N\}$ are invariant under $\cU_\s$.
Consequently, so is the Lyapunov function for the potential
$\widetilde u\in\cL_{od}$ defined by \er{od1}. Therefore, the norm
$\int_0^2|\widetilde u(x)|^2dx$ is invariant under $\cU_\s$; see,
e.g., \cite{K06}. For $v=\cU_\s(u)$, we obtain
$$
2\int_0^1|v(x)|^2dx=\int_0^2|(\wt  u)(x)|^2dx=\int_0^2|\wt
u(x)|^2dx=2\int_0^1|u(x)|^2dx,
$$
which yields $\|\cU_\s(u)\|=\|u\|$.

\no ii) Identity~\er{dU} follows from \er{sym1}. We prove \er{U1}.
First, consider $\s^e\in\gS$ such that $\s_n^e=-1$ for odd $n\in\N$
and $\s_n^e\in\{\pm1\}$ for even $n\in\N$. Let
$u^\bu:=\cU_{\s^e}(u)$. By Lemma~\ref{Tet}, for $n=2j-1$, $j\in\N$,
we have $  \hat\tau_j(u)=\hat\varrho_j(u^\bu),\
\hat\varrho_j(u)=\hat\tau_j(u^\bu) $. These identities and \er{FS}
imply $(\l_n^\pm)_{n\in\N}=(\l_n^\pm)_{n\in\N}\ci\cU_{\s^e}$ because
$$
2\D(\cdot,u)=\varphi_2(1,\cdot,u)+\vartheta_1(1,\cdot,u)
=\vartheta_1(1,\cdot,u^\bu)+\varphi_2(1,\cdot,u^\bu)=2\D(\cdot,u^\bu).
$$
Next, consider $\s^o\in\gS$ such that $\s_n^o=-1$ for even $n\in\N$
and $\s_n^o\in\{\pm1\}$ for odd $n\in\N$. We have $\s^o=(-I)\s^e$
for some $\s^e$ of the preceding type. Hence
$\l_n^\pm=\l_n^\pm\ci\cU_{\s^o}$ for every $n\in\N$, because the
same holds for $\s^e$ and for $\s=-I_{\ell^2}$ by \er{dU}. Finally,
every $\s\in\gS$ can be written as $\s=\s^o\s^e$ for suitable
$\s^o,\s^e\in\gS$. Since both factors preserve
$(\l_n^\pm)_{n\in\N}$, we obtain
$(\l_n^\pm)_{n\in\N}=(\l_n^\pm)_{n\in\N}\ci\cU_\s$.

\no iii) Identities~\er{U1} and \er{U2} follow from Lemma~\ref{Tet}.
\BBox

\no {\bf Proof of Theorem \ref{T3}.}
   Lemma \ref{Tsym} shows that all the maps
$\hat\m\ts \hat\gr, ~\hat\n \ts \hat\gs $, $\hat\n \ts (-\hat\gs) $,
and $\hat\m \ts (-\hat\gr)$ are isomorphic and satisfy \er{enm1}.
Then Theorem \ref{TCM} of Coleman and McLaughlin \cite{CM93,CM93x}
implies that each of these maps is a RAB between $\cL$ and
$\gJ^o(\N)\times\ell^2(\N_o)$, where $\N_o=\N\cup \{0\}$.

The trace formulas \er{trb2} have been proved in Lemma \ref{Tasp4}.
We prove \er{trb3}. Let $u^\bu=\cR_- u=-u(1-x)$. Then we get
$w(x,u^\bu)=w(1-x,u)/w(1,u)$. From \er{enm1}, we obtain $
\hat\m(u)=\hat\m(u^\bu),\ \hat\gr(u)=-\hat\gr(u^\bu)\ $ and
$$
\int_0^1{dx\/w^2(x,u^\bu)}=\int_0^1{w^2(1,u)dx\/w^2(1-x,u)}=w^2(1,u)\int_0^1{dx\/w^2(x,u)},
\qq u_o^\bu=-u_o.
$$
  Substituting these identities into \er{trb2} yields \er{trb3}.
The proof of the other identities is similar. \BBox

\no {\bf Proof of Theorem \ref{T4}.}
 i)  Lemma \ref{Tsym} shows that all the maps
$\hat\t\ts \hat\gt,~ \hat\vr \ts \hat\gu $, $\hat\vr \ts (-\hat\gu)
$ and  $\hat\t \ts (-\hat\gt)$ are isomorphic and satisfy \er{enm2}.
Theorem \ref{Tmi} therefore implies that each of these maps is a
real-analytic bijection between $\cL$ and
$\gJ^1(\N)\times\ell^2(\N)$.

ii) The first trace formulas in \er{trb} have been proved in Lemma
\ref{Tasp4}. The proof of the other trace formulas repeats the proof
in Theorem \ref{T3}. \BBox

\no {\bf Proof of Theorem \ref{T5}.}
 From Lemma  \ref{Tsym}, we conclude that all
two-spectrum maps $\hat\t\star \hat\m, \hat\varrho\star \hat\n$,
$\hat\t\star \hat\n$,  and $\hat\varrho\star \hat\m$ are isomorphic
and satisfy \er{2sm}. From \er{Ev1}, we obtain the identity
$\hat\t\star \hat\m=\wt \m\circ \cE$. Theorem \ref{TCM} of Coleman
and McLaughlin \cite{CM93,CM93x} then  implies that $\hat\t\star
\hat\m=\wt \m\circ \cE$ is a real-analytic bijection between $\cL$
and $\gJ(\N)$. Consequently, each of these maps is a real-analytic
bijection between $\cL$ and $\gJ(\N)$, since they are isomorphic.

We now prove \er{asst2}. By definition of $\gr_n$,
$e^{\gr_n}={1\/|\cD_3(\m_n)|}$. Substituting  this identity into the
trace formula \er{trb} gives
$$
\Big(1-{e^{-2u_o}\/\|1/w\|^2}\Big)-u(1)=2\sum_{n\ge
1}\Big({1\/|\dot\cD_1(\m_n)\cD_3(\m_n)|}-1\Big).
$$
By definition of $\gt_n$, $e^{\gt_n}={1\/|\cD_1(\t_n)|}$.
Substituting  this identity into the  trace formula \er{trb} gives
$$
u(1)=2\sum_{n\ge
1}\Big({e^{\gt_n}\/|\dot\cD_3(\t_n)|}-1\Big)=2\sum_{n\ge
1}\Big({1\/|\dot\cD_3(\t_n)\cD_1(\t_n)|}-1\Big),
$$
and summing these identities yields the first trace formula in
\er{asst2}. The proof of the second one is similar. \BBox

We prove that the sequence $1, {\pa \hat\gr_n\/\pa u}, {\pa
\hat\m_n\/\pa u}, \ n\in \N$, is a basis of $\cL$.  The gradients of
$\hat\gr_0, \hat\m_n, \hat\gr_n$ satisfy the following relations,
which we will use later on. These relations express the fact that
$\hat\m_n$ and $\hat\gr_n$ are canonical coordinates on $\cL$.

\no {\bf Proof of Theorem \ref{Tcv}.} Recall that we have defined
the formal symplectic form $ f\wedge g=\int _0^1 f{d\/dx} gdx, $
where $f, g, f', g'\in L^2(0,1)$. The proof follows the argument
for the case $\cL^o$ from \cite{K00}. Note that if $f(0)=f(1)$ and $
g(0)=g(1)$, then $f\wedge g=-g\wedge f$.


\no  $\bu$ Consider $\pa \m_n\we \pa\m_j, n\neq j$, since the case
$n=j$ is simple. We need the following identities. Let $y_n, y_j$ be
solutions of Eq. \er{e1}, i.e., $ -w ^{-2}(w^2y')'=\l^2 y$, with
$\m_n , \m_p$ respectively. Then the derivative of the Wronskian
$W=W(y_n,y_j)=\{y_n,y_j\}_w=w^2(y_ny_j'-y_n'y_j)$ satisfies
 \[
 W'=(\m_n^2-\m_j^2)w^2y_ny_j.
\]
Define the following function
$$
  R=R(y_n,y_j)=w^2{\m_n^2y_ny_j'-\m_j^2y_n'y_j\/ \m_n^2-\m_j^2}.
$$
Applying \er{e1} once more, we obtain
\[
\lb{qq1}
R'=w^2y_n'y_j',
\]
\[
\lb{qq2}
  (w^2 (y_n^2)')'=2((w^2 y_n')y_n)'=2w^2 ((y_n')^2-\m_n^2y_n^2).
\]
We introduce the normalized Dirichlet eigenfunctions $f_n:=r_n\F
(x,\m_n(u),u)$, where the constant $r_n>0$ is such that
$\|f_n\|_{w}=1$.  Then, using $\pa \m_n(0)=\pa \m_n(1)=0$ for all
$n$, from \er{gmn} we obtain
\[
\pa \m_n\we \pa\m_j={1\/2}\int_0^1F(t)dt,\qqq
F=\pa\m_n(\pa\m_j)'-(\pa\m_n)'\pa\m_j.
\]
Let $W_1=W(f_n,f_j), R_1=R(f_n,f_j)$. Then using \er{gmn}, \er{qq1},
and \er{qq2}, we obtain
$$
F={w^2\/4\m_n\m_j} [(f_n^2)'(w^2 (f_j^2)')' - (f_j^2)'(w^2
(f_n^2)')'] ={w^2\/4\m_n\m_j}[f_nf_n'((f_j')^2-\m_jf_j^2)-
f_jf_j'((f_n')^2-\m_n^2f_n^2)]
$$
$$
= {w^2\/\m_n\m_j}[f_n'f_j'W_1+f_nf_jw^2(\m_n^2f_nf_j'-\m_j^2f_jf_n')]
={1\/\m_n\m_j}[w^2f_n'f_j'W_1+w^2(\m_n^2-\m_j^2)f_nf_jR_1].
$$
Then (2.25-26) imply
$$
F= (R_1'W_1+W_1'R_1)/(\m_n\m_j)=(W_1R_1)'/(\m_n\m_j).
$$
Substituting this identity into (2.28) gives
$$
\pa \m_n\we \pa\m_j=\int _0^1F(x)dx=(W_1R_1)/(2\m_n\m_j)|_0^1=0.
$$
The proof that $\pa \t_n\we \pa\t_j=0$ is analogous.

\no $\bu$ We prove that $a_n\we a_j=0$ for all $n,j\in\N$, where
$a_n=2w^2\F'(\cdot,\m_n,u)\vT (\cdot,\m_n,u)$. It suffices to
consider $n\neq j$, since the case $n=j$ is immediate. Using
$a_n(0)=a_n(1)=2$ for all $n$, we have
$$
a_n\we a_j={1\/2}\int_0^1 F_2(x)dx,\qqq F_2=a_na_j'-a_n'a_j.
$$
Let $W_2=W(\vt_n,\vt_j)$ and $ R_2=R(\vp_n,\vt_j)$, where $ \vt_n=
\vT(\cdot,\m_n(u),u), \  \vp_n= \F (\cdot,\m_n(u),u). $ From (1.12)
and the definition of $F_2$ and $ a_n$, we obtain
$$
F_2=4w^2\vp_n'\vt_n
(w^2\vp_j'\vt_j)'-4(w^2\vp_n'\vt_n)'w^2\vp_j'\vt_j
$$
$$
=4w^4 \rt[ \vp_n'\vt_n (\vp_j'\vt_j'-\m_j^2\vp_j\vt_j) -
 \vp_j'\vt_j (\vp_n'\vt_n'-\m_n^2\vp_n\vt_n)      \rt]
$$
$$
=4w^2 \rt[ w^2\vt_n\vt_j (\m_n^2\vp_n\vp_j'-\m_j^2\vp_j\vp_n') +
 \vp_j'\vp_j' W_3 \rt]=
 4 \rt[  R_2W_2' + R_2' W_2 \rt]=4(R_2W_2)',
$$
which yields
$$
a_n\we a_j={1\/2}\int_0^1F_2(t)dt=2\int_0^1(W_2R_2)'dx=0.
$$
\no $\bu$ Consider the case of $a_n\we \pa\m_j$. Using the simple
identity
$$
a_n\we \pa\m_j={1\/2}\int_0^1F_3(x)dx,\qqq F_3=a_n (\pa\m_j)'-a_n'
(\pa\m_j),
$$
we conclude that
$$
F_3=[-w^2\vp_n'\vt_n(w^2(f_j^2)')'+
(w^2\vp_n'\vt_n)'w^2(f_j^2)']/\m_j
$$
$$
 =w^4 \rt[(f_j^2)'(\vp_n'\vt_n'-\m_n^2\vp_n\vt_n)-
2\vp_n'\vt_n ((f_j')^2-\m_j^2f_j^2)\rt]/\m_j.
$$
Then we have
\[
F_3=2w^4r_n^2\rt[ \vp_n'\vp_j'(\vt_n'\vp_j-\vt_n\vp_n')+ \vt_n\vp_j
(\m_j^2 \vp_n'\vp_j -\m_n^2\vp_n\vp_j')\rt]/\m_j .
\]
Now consider the case $n=j$. Then by (2.1) and (2.29),
$F_3=-4w^2(f_n')^2,$ and we have
$$
a_n\we \pa\m_n=-(1/\m_j)\int_0^1w^2(f_n')^2dx
=-\m_n\int_0^1w^2(x)f_n^2(x)dx=-\m_n,
$$
which yields (2.23) for $n=j$.

\no Now consider the case $n\neq j$. Let $W_2=W(\vt_n,\vp_j),
R_2=R(\vp_n,\vt_j)$. Then by (2.29) and (2.25-26),
$$
F_3=-{2w^2r_n^2\/\hat\m_j}\rt[ \vp_n'\vp_j'W_2+\vt_n\vp_j
R_2(\hat\m_n^2-\hat\m_j^2)\rt] =  -{2\/\hat\m_j}\rt[
R_2'W_2+W_2'R_2\rt]=-{2\/\hat\m_j}(W_2R_2)',
$$
and we obtain (2.23)
$$
a_n\we \pa\hat\m_j=-{1\/\m_j}\int_0^1(W_3R_3)'dx=0.
$$
Collecting these identities we have
\[
a_n\we a_j=0,\qqq
 a_n\we \pa \hat\m_j=-\hat\m_j\d_{n,j}, \qqq \pa \hat\m_n\we \pa\hat\m_j=0,
 \qq n,j\in\N.
\]
Using these identities, we follow the argument in \cite{PT87}.
 For example, we obtain
$$
\pa \hat\gr_n\we \pa \hat\m_j=(a_n+C_n\pa \hat\m_n)\we \pa \hat\m_j
=a_{n}\we \pa \hat\m_j=- \hat\m_j\d_{nj}.
$$
The proof of the other identities is similar.

To show that the sequence $\{ \pa\hat\m_n(u),
\pa\hat\gr_{n-1}(u)\}_{n\in \N}$, $u\in\cL$, is a basis for $\cL$,
we use the following basis criterion (see \cite{Ba51} and also,
e.g., \cite[p.~163]{PT87}).

\no {\it  Let $\{e_n^o\}_{n\in\N}$ be an orthogonal basis of the
Hilbert space $\mH$. Assume that $\{e_n\}_{n\in\N}$ is another
sequence of vectors in $\mH$ that either spans $\mH$ or is
$\o$-linearly independent. If, in addition,
\[
\lb{ob1} \sum_{n\in\N}\|e_n-e_n^o\|^2<\iy
\]
holds, then $e_n$, $n\in\Z$, is also a basis of $\mH$. Moreover, the
map $v\to(\lan v,e_n\ran)_{n\in\Z}$ is a linear isomorphism from
$\mH$ onto $\ell^2$.} Recall the definition of  $\o$-linear
independence: the equality $\sum_{n=1}^{\infty} c_n e_n = 0$ with
$(c_n) \in \ell^2$ implies $c_n = 0$ for all $n$ (in particular,
ordinary linear independence suffices, since $T = I - A$ is a
Fredholm operator of index $0$).

Using asymptotics \er{gmn3} and \er{grn4}, we conclude that our
functions satisfy \er{ob1}, and the symplectic relations \er{cv1}
give that $\{ \pa\hat\m_n(u), \pa\hat\gr_{n-1}(u)\}_{n\in \N}$ is
$\o$-linearly independent. Thus the sequence $\{ \pa\hat\m_n(u),
\pa\hat\gr_{n-1}(u)\}_{n\in \N}$, $u\in\cL$, is a basis for $\cL$.
 $\BBox$

 \no {\bf Proof of Theorem \ref{Tszs}.} The proof follows from Lemmas \ref{Tsps} and \ref{Tfs}.
 \BBox

\subsection{Inverse problems with mixed boundary conditions}

Consider the weighted operator $\I_{21}$ with mixed boundary conditions
$$
\I_{21}y=-w^{-2}(w^2y')',\qqq \qqq y'(0)=y(1)=0, \qq \hat\vr_n, n\in
\N.
$$
Recall that $\vT(1,\hat\vr_n)=0$ for each $n\in\N$. Define the
corresponding normalizing constants and  the corresponding {\it
normalizing } mappings by
$$
\hat\gd_n= -\log
{\|\vT(\cdot,\hat\vr_n)\|_w^2\/\|\vT_0(\cdot,\hat\vr_n^o)\|^2}
=-\log (2\|\vT(\cdot,\hat\vr_n)\|_w^2), \qqq u\to \gd   =(\gd_n
)_{n\in \N}.
$$

We also consider the following mixed problem for weighted operators
$$
\I_{12}y=-w^{-2}(w^2y')',\qqq \qqq y(0)=y'(1)=0, \qq \hat\t_n, n\in
\N,
$$
where $\F'(1,\hat\t_n)=0$.  Define the corresponding normalizing
constants by
$$
\hat\gc_n=-\log
{\|\F(\cdot,\hat\t_n)\|_w^2\/\|\F_0(\cdot,\hat\t_n^o)\|^2} =-\log
\rt( 2(\t_n^o)^2   \|\F(\cdot,\hat\t_n)\|_w^2 \rt), \qqq u\to \gc
=(\gc_n )_{n\in \N}.
$$
Note that these normalizing constants satisfy $\gc_n(0)=\gd_n(0)=0$
for all $n\in\N$. We have
\begin{equation}
\label{ss2q}
\begin{aligned}
\|\vT(\cdot,\hat\vr_n)\|_w^2=w^2(1)\dot
\vT(1,\hat\vr_n)\vT'(1,\hat\vr_n)/(2\hat\vr_n),
\\
\|\F(\cdot,\hat\t_n)\|_w^2=-w^2(1)\dot \F'(1,
\t_n)\F(1,\hat\t_n)/(2\hat\t_n).
\end{aligned}
\end{equation}
We state the results of \cite{AH05} in a form suited to our purposes.

\begin{theorem}  \lb{Tah}
 i) The mapping  $\hat\vr\ts \hat\gd:\cL\to \cJ^1(\N)\ts \ell^2(\N)
$ is a bijection between $\cL$ and $\cJ^1(\N)\ts \ell^2(\N)$.

\no ii)  The mapping $\hat\t\ts \hat\gc$ from $\cL$ to
$\gJ^o(\N)\ts \ell^2(\N)$ is a bijection between $\cL$ and
$\gJ^o(\N)\times\ell^2(\N)$.

\end{theorem}

\begin{proposition} \label{Taa}
Let $u\in\cL$. Then the following identities and asymptotics  hold:
\[
\label{aa1} \|\F(\cdot,\hat\t_n,u)\|_w^2=e^{-\hat\gt_n} (-1)^n\dot
\F'(1, \t_n)/(2\hat\t_n^2),
\]
\[
\label{aa2}
e^{-\hat\gc_n}={\|\F(\cdot,\hat\t_n,u)\|_w^2\/\|\F_o(\cdot,\hat\t_n^o)\|^2}
=e^{-\hat\gt_n} (-1)^n\dot \F'(1, \t_n)(\hat\t_n^o/\hat\t_n)^2.
\]
ii) Let $\f(\l)=\prod_{j=1}^{\iy}\frac{z_j^2\!-\!\l^2}{(\t_j^o)^2}$,
where $z_j=\t_j^o+p_j$ and $(z_j)_1^\iy\in\cJ^1(\N)$. Then
\begin{equation}
\label{aa3}
\begin{aligned}
\log \big((-1)^n\f'(z_n)\big)=\ell^2(n),
\end{aligned}
\end{equation}
\begin{equation}
\label{aazz}
\begin{aligned}
\log \big((-1)^n\f'(z_n)\big)=\ell_1^2(n)\qq \as \qq p_n={c+\ell^2(n)\/\t_n^o},
\end{aligned}
\end{equation}
for some $c\in\R$,  as     $n\to \pm\infty$.

\end{proposition}

\no{\bf Proof.} i) Using $e^{-\hat\gt_n}=
(-1)^{n+1}w(1)\hat\t_n\F(1,\hat\t_n)$, we rewrite
$\|\F(\cdot,\hat\t_n,u)\|_w^2$ in the following form
$$
\begin{aligned}
\|\F(\cdot,\hat\t_n,u)\|_w^2=-w^2(1){\F(1,\hat\t_n)\dot \F'(1,
\t_n)\/(2\hat\t_n)}
\\
=\rt[(-1)^{n+1}w^2(1)\hat\t_n\F(1,\hat\t_n)\rt] {(-1)^n\dot \F'(1,
\t_n)\/(2\hat\t_n^2)}=e^{-\hat\gt_n} {(-1)^n\dot \F'(1,
\t_n)\/2\hat\t_n^2}.
\end{aligned}
$$
Thus, for the corresponding normalizing constants and norming
constants, we obtain
$$
\begin{aligned}
e^{-\hat\gc_n}={\|\F(\cdot,\hat\t_n,u)\|_w^2\/\|\F_o(\cdot,\hat\t_n^o)\|^2}
=2(\hat\t_n^o)^2\|\F(\cdot,\hat\t_n,u)\|_w^2=e^{-\hat\gt_n}
{(-1)^n\dot \F'(1, \t_n)\/(\hat\t_n/\hat\t_n^o)^2},
\end{aligned}
$$
ii) The asymptotic relation   \er{aazz} was proved in \cite{CK09}.
We show \er{aa3}. For $\f'(\l)$, we have
\[
\f'(z_n)=-{2z_n\/ (\t_n^o)^2} \prod_{j=1, j\ne
n}^{\iy}\frac{z_j^2\!-\!z_n^2}{(\t_j^o)^2}=-{\rm v.p.}
{1\/\t_n^o}\prod_{j\in \Z, j\ne n}\frac{z_j\!-\!z_n}{\t_j^o}.
\]
We have
$\cos\l=\prod_{j=1}^{\iy}\frac{(\t_j^o)^2\!-\!\l^2}{(\t_j^o)^2}$.
Let
  $a_{j,n}=\frac{p_j-p_n}{\t_j^o-\t_n^o}$, where $z_j=\t_j^o+p_j$.
 Then, using $-\sin\t_n^o=(-1)^{n}$, we have
$$
\begin{aligned}
&{\f'(z_n)\/(-1)^n}={\rm v.p.} \prod_{j\in \Z, j\ne
n}\frac{z_j\!-\!z_n}{\t_j^o-\t_n^o}={\rm v.p.} \prod_{j\in \Z, j\ne
n}\big(1+a_{j,n}\big),
\end{aligned}
$$
which yields
$$
\begin{aligned}
&\log ((-1)^n\f'(z_n))={\rm v.p.} \sum_{j\in \Z, j\ne n}\rt(
\frac{p_j\!-\!p_n}{\t_j^o-\t_n^o}+O(a_{j,n}^2)\rt)
\\
& ={\rm v.p.}\sum_{j\ne n}\frac{p_j-p_n}{\pi(j-n)}+\ell^1(n)= {\rm
v.p.}\sum_{j\ne n}\frac{p_j}{\pi(j-n)}+\ell^1(n)=\ell^2(n),
\end{aligned}
$$
which yields \er{aa1}, since $\sum_{j\ne
n}\frac{p_j}{j-n}=\ell^2(n)$ as $n\to \pm \iy$ and ${\rm
v.p.}\sum_{j\ne n}\frac1{j-n}=0$. \BBox

We now prove the following theorem.

\begin{theorem}  \lb{Tmi}
 i)  The mapping $\hat\t\ts \hat\gt$ from $\cL$ to
$\gJ^1(\N)\ts \ell^2(\N)$ is a real-analytic bijection between $\cL$
and $\gJ^1(\N)\times\ell^2(\N)$.

\no ii)  The mapping $\hat\vr\ts \hat\gu$ from $\cL$ to
$\gJ^1(\N)\ts \ell^2(\N)$ is a real-analytic bijection between $\cL$
and $\gJ^1(\N)\times\ell^2(\N)$.

\end{theorem}

\no {\bf Proof.} We consider the mapping $f=\hat\t\ts \hat\gt$, the
proof for $\hat\vr\ts \hat\gu$ is similar. By Lemma \ref{Taenc}, the
mapping $f$ from $\cL$ to $\gJ^1(\N)\ts \ell^2(\N)$ is real
analytic.

Using the asymptotic estimate (1.18), we see that ${\pa \hat\t\ts
\hat\gt\/\pa u}$  is the sum of the Fourier transform ${\pa
\hat\t\ts \hat\gt\/\pa u}\big|_{u=0}=\Phi$ and a compact operator
for all $u\in \cL$. That is
 ${\pa \hat\t\ts \hat\gt\/\pa u}  -(1/\sqrt 2)\Phi$ is a compact operator;
  consequently,
${\pa f\/\pa u} $ is a Fredholm operator. By Theorem \ref{Tcv}, the
sequences $\{ \{ \pa\hat\t_n(u), \pa\hat\gt_{n}(u)\}_{n\in \N},.. $,
$u\in\cL$, forms basis for $\cL$. It follows that the derivative
${\pa \hat\t\ts \hat\gt\/\pa u}$ is invertible.  Hence $f$ is a
local real-analytic isomorphism from $\cL$ to $\gJ^1(\N)\ts
\ell^2(\N)$.

We prove that the map $\hat\t\ts \hat\gt$ from $\cL$ to
$\gJ^1(\N)\ts \ell^2(\N)$ is a surjection. The proof of injectivity
is analogous. Let $z\ts b\in \gJ^o(\N)\ts \ell^2(\N)$. Define the
function $ \f(\l)=
\prod_{j=1}^{\iy}\frac{z_j^2\!-\!\l^2}{(\t_j^o)^2}$, which is
entire. From \er{aa3}, we conclude that $ \log
\big((-1)^n\f'(z_n)\big)=\ell^2(n)$ as $n\to \iy. $ We define
$c_n\in \R, n\in\N$, by the identity
\[
\begin{aligned}
\lb{df2} e^{-c_n}=e^{-b_n} {(-1)^n
\f'(z_n)\/(z_n/\hat\t_n^o)^2}, \qqq c=(c_n)_{n\in\N}.
\end{aligned}
\]
By Theorem \ref{Tah} ii), for $z\ts c\in \gJ^o(\N)\ts \ell^2(\N)$,
there exists a unique $u\in\cL$ such that $a\ts c=\hat \t(u)\ts \hat
\gc(u)$. From \er{df2} and Proposition \ref{Taa}, we deduce that
$b=\hat\gt(u)$; hence, $f$  is a surjection. \BBox

\subsection{Symmetric ZS operators}
We consider the symmetric  Zakharov--Shabat operators (hereafter
referred  to as SZS operators) on the interval $[0,1]$ under
Dirichlet and Neumann  boundary conditions
\begin{equation}
\label{sdd}
\begin{aligned}
&   S_{11}f=Jf'+Vf,\qqq f_1(0)= \textstyle f_1(1)=0, \qq
\{eigenvalues \ \m_n, n\in \Z\} \ Dirichlet
\\
&  S_{22}f=Jf'+Vf,\qqq f_2(0)=\textstyle f_2(1)=0,  \qq
\{eigenvalues \ \n_n, n\in \Z\} \ Neumann
\end{aligned}\ \ \ ,
\end{equation}
where $f=(f_1,f_2)^\top$ is the vector function and under the
so-called mixed boundary conditions:
\begin{equation}
\label{smc}
\begin{aligned}
&  S_{12}f=Jf'+Vf,\qqq  \ f_1(0)=\textstyle f_2(1)=0, \qq
\{eigenvalues \ \t_n, n\in \Z\} \ (mixed, \ 1 \ type)
\\
& S_{21}f=Jf'+Vf,\qqq  f_2(0)=\textstyle f_1(1)=0, \qq \{eigenvalues
\ \vr_n, n\in \Z\} \ (mixed, \ 2  \ type).
\end{aligned}
\end{equation}
The matrix $J$ and the matrix-valued potential $V$ are given by
$$
\begin{aligned}
 J= \ma 0&1\\-1&0\am,\qq
V= u\ma 0& 1\\ 1& 0\am=uJ_2,\qq  J_2= \ma 0&1\\1&0\am, \qq u\in \cL.
\end{aligned}
$$
For each $i,j=1,2$, the spectrum of $S_{ij}$ consists of a sequence
of simple  eigenvalues. Let $\mu_n$ and $\nu_n, n\in \Z$, be the
eigenvalues of the Dirichlet and Neumann problems, respectively. Let
$\tau_n$ and $\varrho_n, n\in \Z$ be the eigenvalues of the first
and second problems, respectively, with mixed boundary conditions;
we call the corresponding eigenvalues mixed eigenvalues. These
eigenvalues are simple and satisfy the following interlacing
relations and asymptotic formulas:
$$
\begin{aligned}
& ......<\ol {\tau_1, \varrho_1}<\ol {\mu_1,\nu_1}<\ol {\tau_2,
\varrho_2}< \ol {\mu_2,\nu_2}<...,
\\
& \nu_n,\mu_n=\mu_n^o+o(1),\qq \tau_n, \varrho_n=\tau_n^o+o(1)\qq
\as \ n\to \pm \infty,
\end{aligned}
$$
where $\mu_n^o=\pi n, \t_n^o=\pi (n-{\pi\/2})$.
 We introduce the fundamental solutions (vector functions)
$\vt =(\vt_1, \vt_2)^\top$ and $\vp =(\vp_1, \vp_2)^\top$ of the
equation $Jf'+Vf=\l f $  under the conditions $\vt (0,\l)=(1,
0)^\top$ and $ \vp(0,\l)=(0,1)^\top$. Recall that $\m_n, \t_n$ and
$\n_n, \vr_n, n\in \Z$, are zeros of the functions $\vp_1(1,\l),
\vp_2(1,\l)$ and $\vt_2(1,\l)$,  $\vt_1(1,\l)$, respectively.  To
formulate the inverse problems, we follow P\"oschel and Trubowitz
\cite{PT87} and introduce the real norming constants
$$
\begin{aligned}
& \gr_n=-\log |\vp_2(1,\m_n)|,\  \gs_n=-\log |\vt_1(1,\n_n)|, \qq
\gt_n=-\log |\vp_1(1,\t_n)|, \
 \gu_n=-\log |\vt_2(1,\vr_n)|,
 \\
\end{aligned}
$$
for all $n\in \Z$. Recall that the sequences $(\m_n)_{n\in\Z}$, and
$(\gr_n )_{n\in\Z}$ are canonically conjugate variables for the NLS
equation; see, e.g., \cite{K01}.   Let $\sp(A)$ denote the spectrum
of an operator $A$.  The spectrum of each $S_{ij}, i,j=1,2$, for
each $u\in \cL$ is   symmetric with respect to zero and satisfies

\begin{theorem} \lb{Tszs}
 Let $u\in \cL$. Then  the spectrum $\sp(S_{ij})$ of each $S_{ij}, i,j=1,2$, is
 symmetric with respect to zero and the
norming constants satisfy
\[
\lb{szs1}
\begin{aligned}
&  \sp(S_{11})=(0, \pm\m_1, \pm\m_2,...) \qqq \sp(S_{22})=(0,
\pm\n_1, \pm\n_2,...),
\\
& \sp(S_{12})=( \pm\t_1, \pm\t_2,...), \qqq  \qqq
\sp(S_{21})=(\pm\vr_1, \pm\vr_2,...),
\end{aligned}
\]
\[
\lb{szs2}
\begin{aligned}
 (\m_n, \n_n,\t_n, \vr_n)=(\hat\m_n, \hat\n_n,
\hat\t_n,
  \hat\vr_n),\qq (\gr_{n}, \gs_{ n}, \gt_{ n}, \gu_{n})=(\hat\gr_{n},
\hat\gs_{n}, \hat\gt_{n}, \hat\gu_{n}),\qq
   \forall \ n\in\N.
\end{aligned}
\]
Here  the eigenvalue $\m_0=\n_0=0$ for all $u\in \cL$.

\end{theorem}

In view of this theorem, when studying inverse problems for the
operators $S_{ij}$, $i,j=1,2$, it is enough to consider their
positive eigenvalues. The corresponding spectral maps are
$$
u\to \m=(\m_n)_1^\iy,\qqq u\to \n=(\n_n)_1^\iy,\qqq u\to
\t=(\t_n)_1^\iy,\qqq u\to \vr=(\vr_n)_1^\iy.
$$
$$
\begin{aligned}
& v\to \gr =(\gr_n )_0^\iy,\ \  v\to \gs =(\gs_n )_0^\iy,\ \ u\to
\gt =(\gt_n )_1^\iy,\ \  v\to \gu   =(\gu_n )_1^\iy.
\end{aligned}
$$
We do not need negative eigenvalues and the eigenvalues $\m_0=0,
\n_0=0$.

\begin{corollary}
\label{T6} i) The four-spectra map for the SZS operator $\gf:\cL\to
\ell^2(\N)$ defined by
$$
 \tes u\to \gf=(\gf_j(u))_1^\iy,\qq
\gf_{2j-1}={1\/2}(\varrho_j -\tau_j),\qqq \gf_{2j}={1\/2}(\nu_j
-\mu_), \ \ \ \ \ j\in \N,
$$
is a real-analytic bijection between $\cL$ and $\ell^2(\N)$.

\no ii) The one-spectrum maps and the norming  mappings  for
impedance operators and SZS operators satisfy
$$
(\hat \m,\hat \n, \hat \t, \hat \vr)=(\m,\n,\t,\vr),\qqq (\hat\gr,
\hat\gs, \hat\gt, \hat\gu) =(\gr,\gs,\gt,\gu),\qq \hat \gf=\gf.
$$
Moreover, all results for the one-spectrum maps, the norming
mappings, the four-spectra map,  and the lamplighter mapping for
impedance operators hold for SZS operators, and conversely.

\end{corollary}

\setlength{\itemsep}{-\parskip} \footnotesize \no  {\bf
Acknowledgments.}  The research was supported by Saint-Petersburg
State University for a research project 161726127.


\end{document}